\documentclass[11pt, reqno]{amsart}
\usepackage{amsmath, amssymb, amsthm}
\usepackage{accents}

\usepackage{enumerate, enumitem}
\usepackage[margin=1in]{geometry}
\usepackage{esint}
\usepackage{xcolor}
\usepackage{hyperref}
\hypersetup{colorlinks = true, linkbordercolor = red}

\pdfoutput=1

\newtheorem{theorem}{Theorem}[section]
\newtheorem{prop}[theorem]{Proposition}
\newtheorem{lemma}[theorem]{Lemma}
\newtheorem{coro}[theorem]{Corollary}
\newtheorem{defn}[theorem]{Definition}
\newtheorem{rem}[theorem]{Remark}

\numberwithin{equation}{section}

\def\R{\mathbb{R}}

\def\e{\varepsilon}

\def\m{\mu}
\def\G{\Gamma}
\def\D{\Delta}
\def\O{\Omega}
\def\L{\Lambda}
\def\a{\alpha}
\def\b{\beta}
\def\g{\gamma}
\def\d{\delta}
\def\s{\sigma}
\def\th{\theta}
\def\f{\varphi}
\def\k{\kappa}
\def\l{\lambda}
\def\o{\omega}
\def\r{\rho}
\def\t{\tau}

\def\H{\mathcal{H}}

\def\N{\mathbb{N}}
\def\S{\mathcal{S}}

\def\n{\nabla}
\def\la{\langle}
\def\ra{\rangle}

\def\ind{\mathrm{ind}}
\def\dim{\mathrm{dim}\,}

\def\supp{\mathrm{supp}\,}

\newcommand{\ol}[1]{\overline{#1}}

\newcommand{\chrc}[1]{\mathrm{1}_{#1}}
\renewcommand{\div}{\operatorname{div}}

\def\de{\partial}

\def\Xint#1{\mathchoice
{\XXint\displaystyle\textstyle{#1}}%
{\XXint\textstyle\scriptstyle{#1}}%
{\XXint\scriptstyle\scriptscriptstyle{#1}}%
{\XXint\scriptscriptstyle\scriptscriptstyle{#1}}%
\!\int}
\def\XXint#1#2#3{{\setbox0=\hbox{$#1{#2#3}{\int}$ }
\vcenter{\hbox{$#2#3$ }}\kern-.6\wd0}}

\def\dashint{\Xint-}

\def\E{\mathcal{E}}                 
\def\Tr{\mathrm{T}}                 
\def\FB{\mathrm{FB}} 
\newcommand{\HG}{H^1_{\G}(\O_R)}    
\newcommand{\LH}{L^2_H}             
\newcommand{\Ds}{\mathcal{D}}        

\title[Finite Morse index and finite total mean curvature]{On total mean curvature and Morse index for one-phase free boundaries}

\author{Jos\'e Basulto}
\address{Jos\'e Basulto, Facultad de Matem\'aticas, Pontificia Universidad Cat\'olica de Chile, Avenida Vicu\~na Mackenna 4860, Santiago 7820436, Chile}
\email{jos.basulto@uc.cl}

\author{Nikola Kamburov}
\address{Nikola Kamburov, Facultad de Matem\'aticas, Pontificia Universidad Cat\'olica de Chile, Avenida Vicu\~na Mackenna 4860, Santiago 7820436, Chile}
\email{nikamburov@uc.cl}

\begin{document}

\begin{abstract}

We study the Morse index, with respect to the Alt--Caffarelli functional, of global classical solutions $u$ of the one-phase free boundary problem in $\mathbb{R}^n$. We first establish the equivalence between finite Morse index and stability outside a compact set. Then, for $n\geq 3$, we bound the Morse index of a solution by the \emph{total mean curvature} of its free boundary by adapting the heat kernel method of Li and Yau to the weighted Dirichlet-to-Neumann operator associated with the second variation. For this purpose, we develop scale-invariant Sobolev (bulk and trace) inequalities, specific for the one-phase setting. Finally, we prove that in $\mathbb{R}^3$, finite Morse index implies finite total mean curvature. The results in the paper mirror the corresponding classical theorems in the minimal surface literature. 

\end{abstract}


\bibliographystyle{alpha}
\maketitle

\section{Introduction}

The classical one-phase (also called ``Bernoulli") free boundary problem (FBP) is one of the most widely studied free boundary problems. It arises naturally in fluid mechanics and combustion, and since the work of Alt and Caffarelli \cite{AC81} it has been the model problem for the regularity theory of free boundaries. Given a domain $D\subseteq\R^n$, it concerns nonnegative critical points of the energy functional
\begin{equation}\label{eq:AC}
J(v;D):=\int_D |\n v|^2 + \chrc{\{v>0\}}\, dx, \qquad v: D\to [0,\infty),
\end{equation}
whose Euler--Lagrange equation reads
\begin{equation}\label{FBP}
\left\{
\begin{aligned}
 u\geq 0 & \quad \mbox{in } D, \\
   \Delta  u=0 & \quad \mbox{in } \O:=\{x \in D: u(x)>0\}, \\
   |\n u| = 1 & \quad \mbox{on }  \FB(u):=\de \O\cap D.
  \end{aligned}\right.
\end{equation}
The positive phase $\O$ and the free boundary $\FB(u)$ are unknowns of the problem along with $u$. In this paper, we are interested in \emph{global classical} solutions, i.e.\ solutions $u$ of \eqref{FBP} in $D=\R^n$, for which $\O$ is locally a smooth domain, $u\in C^\infty(\ol{\O}\cap D)\cap C(D)$, and which \emph{do not necessarily minimize energy} locally.

The study of such solutions has been guided by a remarkably faithful analogy with complete minimal hypersurfaces in Euclidean space, elaborated over the years. Already in \cite{AC81}, the regularity theory for minimizers was modeled on that of minimal surfaces, and in both stories it hinges on the classification of globally defined critical points. In fact, in $\R^2$ the analogy becomes literal: Traizet \cite{Tra14} established a correspondence between global classical solutions of the one-phase FBP and complete embedded minimal bigraphs in $\R^3$, which allowed him to classify all solutions of \eqref{FBP} of finite free boundary connectivity in $\R^2$ and connected positive phase. They turn out to be, up to rigid motions and scaling, the half-plane solution $u(x)=x_1^+$, the disk-complement $u(x)=(\log |x|)^+$, and the ``double hairpin'' solution of Hauswirth, H\'elein and Pacard \cite{HHP11}. 

Great strides have been made recently to push the analogy to the stable setting. For the one-phase FBP, the second variation of $J$ at a solution is given by the quadratic form (\cite{CJK})
\begin{equation}\label{eq:secvar}
Q(\f,\f; D) := \int_{\O} |\n \f|^2 \, dx - \int_{\FB(u)} H \f^2 \, d\s, \quad \text{for } \f \in C^1_c(\ol{\O}\cap D),
\end{equation}
where $H$ is the mean curvature of $\FB(u)$ with respect to the outer unit normal $\nu$:
\begin{equation}\label{eq:meancurv}
H = \text{div}(\n u/|\n u|)=-u_{\nu\nu}=\frac{1}{2}\de_\nu|\n u|^2 \quad \text{on FB}(u).
\end{equation}
We say that $u$ is \emph{stable} in $D$ if $Q(\cdot, \cdot; D)\geq 0$. The degree of instability of $u$ is then measured by its Morse index, defined as follows: for an open set $U\subseteq D$ we let
\[
\ind(u;U):=\sup\big\{\dim E:\ E\subseteq C^1_c(\ol{\O}\cap U)\ \text{a linear subspace with } Q(\f,\f;D)<0 \text{ for all } \f\in E\setminus\{0\}\big\}.
\]
If $u$ is a global classical solution, we set $\ind(u):=\ind(u;\R^n)$.

Global stable classical solutions of \eqref{FBP} are known to have flat free boundaries in dimensions $n=2$ (\cite{KW24}) and $n= 3$ (\cite{CFFS25}). This rigidity, commonly referred to as a ``stable Bernstein theorem" has powerful implications for local curvature estimates (\cite{KW24, CFFS25}). In fact, the rigidity was recently announced to go all the way up to dimension $n=6$: first, in $n=4$ by Fern\'andez-Real and Serra \cite{FR-Serra26-Bern4D} and then in $5\leq n \leq 6$ by Long and Zhou \cite{longzhou26}. This is the optimal dimension, since the singular minimizing cone of De Silva and Jerison \cite{DSJcone} in $\R^7$ is accompanied by a family of smooth global minimizers (\cite{DSDJShah, EdeSpoVel24}), whose graphs foliate the half-space in $\R^8$. The free boundary picture then stands in faithful parallel with the Bernstein problem for stable minimal surfaces, where complete two-sided stable minimal hypersurfaces $\Sigma^{n-1}\subset \R^n$ are flat up to dimension $n=7$ (by the results of \cite{dCP79, FCS80, Pog81, CL24, CLMS26, Maz24, HLW26}), whereas in $\R^8$ the Simons cone \cite{Simons68} is accompanied by the Hardt--Simon foliation \cite{HardtSimon85}, consisting of smooth area-minimizing minimal hypersurfaces. 

Beyond stable surfaces, the natural class to consider comprises minimal surfaces of finite Morse index. The theory of complete minimal hypersurfaces $\Sigma^{n-1}$ of finite index in $\R^n$ is built around three core principles, which link the degree of (in)stability to the asymptotic geometry:
\begin{enumerate}[label=(M\arabic*)]
\item\label{M1} \emph{Finite index is equivalent to stability outside a compact set} (Fischer-Colbrie \cite{FC85}); moreover, both are equivalent to the existence of a positive Jacobi field outside a compact set.

\item\label{M2} \emph{Finite total curvature implies finite index.} This was proved by Fischer-Colbrie  \cite{FC85} and Tysk \cite{Tys87} in $\R^3$, and by Tysk \cite{Tys89} in all dimensions $n\geq 4$. Specifically, by adapting the method of Li and Yau \cite{LiYau83}, Tysk obtained a quantitative estimate on the index of $\Sigma$ in the form of a \emph{Cwikel--Lieb--Rozenblum} (\cite{Cwi77, Lie76, Roz72}) type bound for $n\geq 4$: $$\ind(\Sigma^{n-1})\leq C(n)\int_\Sigma |A|^{n-1}.$$

\item\label{M3} \emph{Finite index implies finite total curvature}, $\int_\Sigma|A|^{n-1}<\infty$, in low dimensions:
\begin{itemize}
\item in $\R^3$: Fischer-Colbrie \cite{FC85}, Gulliver \cite{Gul86};
\item in $\R^{n}$, $4\leq n\leq 7$, assuming Euclidean volume growth: Tysk \cite{Tys89}, using the Schoen--Simon--Yau curvature estimates \cite{SSY75, SS81};
\item in $\R^n$, $4\leq n \leq 6$, without any growth assumption: Chodosh--Li \cite{CL24}, Chodosh--Li--Minter--Stryker \cite{CLMS26} and Mazet \cite{Maz24}, as a consequence of the stable Bernstein theorem in these dimensions.
\end{itemize}
\end{enumerate}
Finite total curvature is, in turn, the setting of the classical rigidity results. For instance, Schoen \cite{Sch83} proved, by the moving plane method, that the catenoid is the only complete embedded minimal surface of finite total curvature with two ends, and L\'opez and Ros \cite{LR91} that the plane and the catenoid are the only ones of genus zero.

The relevance of finite index extends well beyond the Euclidean theory: since variational methods such as min-max produce critical points with controlled Morse index rather than minimizers, understanding the structure of finite index solutions is central to the existence and regularity theory of many geometric problems. For results in this direction, we refer the reader to \cite{LiWang02, ChodoshMaximo16, MN16, CKM17, ACS18} for minimal hypersurfaces and \cite{WW19, GWW20, CM20, LWWW26, FS26} for the Allen--Cahn equation, as well as the references therein.

\subsection*{Finite index for one-phase free boundaries}

Formally minimizing $\int_\O|\n\f|^2$ among the extensions of a given trace $\f|_{\FB(u)}$ in the formula \eqref{eq:secvar} for the second variation, one sees that $Q$ is the quadratic form, associated to the operator $\L-H$ on the free boundary, where $\L$ is the Dirichlet-to-Neumann operator of $\O$. Comparing with the Jacobi operator $-\D_\Sigma-|A|^2$ of a minimal hypersurface $\Sigma$, the mean curvature $H$ of the free boundary assumes the role of the square of the second fundamental form $|A|^2$, and the first-order operator $\L$ the place of the Laplacian. Accordingly, the notion of \emph{total curvature} for the free boundary $\G:=\FB(u)$ is the \emph{total mean curvature}
\[
\|H\|_{L^{n-1}(\G)}^{n-1}=\int_{\G} |H|^{n-1}\, d\s.
\]
Note that the quantity is invariant under the scaling $u\mapsto u_r(x):=u(rx)/r$, which preserves \eqref{FBP}.
Here we would like to underscore that the mean curvature $H\geq 0$ is nonnegative as a consequence of \eqref{eq:meancurv}, since the gradient $|\nabla u|$ of a global classical solution to \eqref{FBP} is bounded by $1$ (\cite[Proposition A.5]{KW24}).

The study of global solutions of finite Morse index to \eqref{FBP} was initiated in our paper \cite{BK24}, where we showed that finite index implies stability outside a compact set and characterized the index spectrally. In the same paper we proved that, in the plane, a global solution $u:\R^2\to[0,\infty)$ of finite index has finite total mean curvature, $\int_{\FB(u)}H\,d\s<\infty$. Consequently, the free boundary $\FB(u)$ has finitely many connected components, and Traizet's classification once again yields the half-plane, the disk complement and the double hairpin solutions as the only examples with connected positive phase and finite Morse index.

Very recently, Fern\'andez-Real, Florit-Simon and Serra \cite{FFS26} obtained a striking classification in any dimension $n \geq 3$, for which the stable Bernstein theorem is true. In those dimensions every global classical solution of finite Morse index must be, up to rigid motions and scaling, either flat, or the ball complement solution $\frac{1}{n-2}(1-|x|^{2-n})_+$, or axially symmetric, with a catenoid-like free boundary bounding a zero phase of the form $\{(x',x_n)\in \R^{n-1}\times \R: |x'|\geq 1,\ |x_n|\leq g(|x'|)\}$. In the spirit of Schoen \cite{Sch83}, their proof proceeds by the moving plane method after obtaining a refined asymptotic expansion of the solution at infinity. Moreover, their \cite[Theorem 5.3]{FFS26} shows that finite total mean curvature by itself (without any stability assumption) yields the same symmetry conclusion in every dimension $n\geq 3$, which makes it a natural class to study in arbitrary dimensions.

The purpose of this paper is to establish the counterparts of the three principles \ref{M1}--\ref{M3} for the one-phase FBP, and thus to complete the dictionary at the level of finite index:
\[
 \text{finite total mean curvature} \quad \Longrightarrow \quad \text{finite Morse index} \quad \Longleftrightarrow \quad \text{stability outside a compact set}.
\]
We also give a proof of the implication ``finite index $\Longrightarrow$ finite total mean curvature'' in $\R^3$. We remark that the latter result is already contained in the free boundary asymptotic expansion, obtained by \cite{FFS26} (for all dimensions in which the stable Bernstein theorem is true), but here we provide a proof for dimension $n=3$ by a different method.

Our first result is the free boundary analogue of \ref{M1}.

\begin{theorem}\label{thm:stableoutside}
Let $u$ be a global classical solution of \eqref{FBP} in $\R^n$, $n\geq 2$. Then the following are equivalent:
\begin{enumerate}[label=(\alph*)]
\item $\ind(u)<\infty$;
\item $u$ is stable outside a compact set;
\item There exists $\rho>0$ and a positive Jacobi field $h$ on $\ol{\O}\setminus \ol{B_\rho}$, i.e. a positive harmonic function $h\in C^\infty(\ol{\O}\setminus \ol{B_\rho})$ that solves $h_\nu - H h = 0$ on $\G\setminus \ol{B_\rho}$.
\end{enumerate}
\end{theorem}
The implications (a) $\Rightarrow$ (b) $\Rightarrow$ (c) are contained in \cite[Proposition 3.4]{BK24}; in this paper, we establish (c) $\Rightarrow$ (a). The second result is the free boundary analogue of \ref{M2}, in the quantitative form of Tysk's theorem.

\begin{theorem}\label{thm:main}
Let $n\geq 3$. There exists a dimensional constant $C(n)>0$ such that every global classical solution $u$ of \eqref{FBP} in $\R^n$ satisfies
\[
\ind(u) \leq  C(n)\int_\G |H|^{n-1}\,d\s.
\]
More precisely, $\ind(u;B_R) \leq  C(n)\int_{\G\cap B_R} H^{n-1}\,d\s$ for every $R>0$, and one can take $C(n)=(e C_*^2)^{n-1}$, where $C_*=C_*(n)$ is the constant in the trace inequality \eqref{prop:trace:interpol:L2}. In particular, finite total mean curvature implies finite Morse index.
\end{theorem}

Theorem \ref{thm:main} is a Cwikel--Lieb--Rozenblum bound for the operator $\L-H$ on the $(n-1)$-dimensional free boundary.  We prove Theorem \ref{thm:main} by adapting the heat kernel method of Li and Yau \cite{LiYau83}, as Tysk did for minimal hypersurfaces. The relevant heat semigroup is the one generated by a \emph{weighted} Dirichlet-to-Neumann operator $L=\frac{1}{H}\L$ on $\G\cap B_R$, in which the potential $H$ is turned into a weight, so that the index $\ind(u;B_R)$ is obtained by counting the number of eigenvalues below $1$ of $L$. What underlies the method analytically are the scale-invariant Sobolev and trace inequalities on one-phase domains (Appendix \ref{app:Sobolev}), which hold for every global solution with constants depending only on $n$. They play the role that the Michael--Simon Sobolev inequality plays in Tysk's argument, and may be of independent interest. Together with \cite[Theorem 5.3]{FFS26}, Theorem \ref{thm:main} shows that global solutions of finite total mean curvature in any dimension $n\ge 3$ are both axially symmetric and of finite Morse index. 

In three dimensions, we prove the converse of Theorem \ref{thm:main}, which is the analogue of \ref{M3}.

\begin{theorem}\label{thm:3D}
Let $u$ be a global classical solution of \eqref{FBP} in $\R^3$ of finite Morse index $\ind(u)<\infty$ and $\FB(u)\neq \emptyset$. Then
$$\int_\G H^2\,d\s<\infty.$$
Moreover, either $u$ is a half-space solution, or $u$ is a ball complement solution, or its free boundary $\G$ has two ends, i.e.\ there is $R_0>0$ such that $\G\cap\ol{B_{R_0}}$ is a compact surface whose boundary $\G\cap\de B_{R_0}$ consists of two closed curves, with $\G\setminus B_{R_0}$ diffeomorphic to $(\G\cap\de B_{R_0})\times[R_0,\infty)$.
\end{theorem}

The proof of Theorem \ref{thm:3D} uses the Jerison--Savin stability inequality \cite{JS15} in $n=3$. It allows us to bound the total mean curvature on large annuli in terms of the total Gauss curvature of $\G$. The latter is controlled by the Gauss--Bonnet theorem, once we know that $\G$ has finite topology and that its intersections with large spheres have bounded total curvature. This information is obtained from a blowdown analysis and uses the curvature estimates for stable free boundaries in $\R^3$ to obtain that, in the noncompact free boundary case, the blowdowns of $u$ are either a half-space solution $(x_3)^+$ or the wedge $|x_3|$. The latter fact explains the bound on the number of ends, which has no counterpart for minimal surfaces.

Combining Theorems \ref{thm:stableoutside}, \ref{thm:main} and \ref{thm:3D} with \cite[Proposition 3.4]{BK24}, we obtain the full free boundary analogue of \ref{M1}--\ref{M3} in $\R^3$:
\begin{coro}\label{coro:main}
Let $u$ be a global classical solution of \eqref{FBP} in $\R^3$. The following are equivalent:
\begin{enumerate}[label=(\roman*)]
\item $\ind(u)<\infty$;
\item $u$ is stable outside a compact set;
\item $u$ has finite total mean curvature, $\int_\G H^2\,d\s<\infty$.
\end{enumerate}
In this case $\ind(u) \leq  (e\,C_*^2)^2\int_\G H^2\,d\s$. 
\end{coro}
By \cite[Theorem 1.1]{FFS26}, the solutions in Corollary \ref{coro:main} are, up to rigid motions and scaling, the half-plane $x_3^+$, the two-plane $x_3^+ + (x_3+ 1)^-$, the ball complement $(1-|x|^{-1})_+$, or axially symmetric with a catenoid-like free boundary. The class of axially symmetric, catenoid-like solutions contains, in particular, the solution constructed by Liu, Wang and Wei in \cite{LWW21}. It raises the natural question if this solution is the \emph{unique representative} of this class. If so, the classification result of \cite{FFS26} will limit the list of finite Morse index solutions of connected positive phase in dimensions below the critical one to just the half-space, the ball complement and the Liu--Wang--Wei solution, since the latter has finite Morse index, as we show next.

Recall from \cite[Theorem 1]{LWW21} that for every $n\geq3$ there is a global classical solution $u$ of \eqref{FBP} in $\R^n$ with the following properties, where we write $x=(x',x_n)\in\R^{n-1}\times\R$:
\begin{enumerate}[label=(L\arabic*)]
\item\label{L1} $u$ depends only on $|x'|$ and $|x_n|$;
\item\label{L2} the zero phase is $\{u=0\}=\{x:\ |x'|\geq1,\ |x_n|\leq g(|x'|)\}$ for a function $g$ with $g(1)=0$ and $g>0$ on $(1,\infty)$;
\item\label{L3} $\de_{x_n}u>0$ in $\O\cap\{x_n>0\}$.
\end{enumerate}

\begin{coro}\label{coro:LWW}
Let $u$ be a Liu--Wang--Wei solution in $\R^n$, $n\geq 3$. Then $\ind(u)<\infty$.
\end{coro}

\begin{proof}
By \ref{L1}-\ref{L2}, we see that $(\ol{\O}\setminus \ol{B_1})\cap \{x_n=0\} = \emptyset$ and we set
\[
h:=\mathrm{sgn}(x_n)\,\de_{x_n}u \qquad\text{on } \ol{\O}\setminus\ol{B_1}.
\]
Then $h$ is smooth on $\ol{\O}\setminus\ol{B_1}$ and harmonic in $\O\setminus\ol{B_1}$. Since \eqref{FBP} is invariant under translations, $\de_{x_n}u$ solves the linearized problem: it is harmonic in $\O$ and at every point of $\G$, writing $e_n=(e_n\cdot\nu)\nu+e_n^T$ and using $\n u=-\nu$, $D^2u(e_n^T,\nu)=0$ and $D^2u(\nu,\nu)=-H$, we get
\[
\de_\nu(\de_{x_n}u)=D^2u(e_n,\nu)=-H\,(e_n\cdot\nu)=H\,\de_{x_n}u .
\]
Hence $\de_\nu h=Hh$ on $\G\setminus\ol{B_1}$. By \ref{L1} and \ref{L3}, $h>0$ in $\O\setminus\ol{B_1}$. Moreover, $h>0$ on $\G\setminus\ol{B_1}$: otherwise $h$ would attain its minimum value $0$ over a small one-sided neighborhood at some $p\in\G\setminus\ol{B_1}$, and the Hopf lemma would give $\de_\nu h(p)<0$, contradicting $\de_\nu h(p)=H(p)h(p)=0$. By the equivalence of Theorem \ref{thm:stableoutside}, we conclude $\ind(u)<\infty$.
\end{proof}

\begin{rem}
That the Liu--Wang--Wei (LWW) solution is stable outside a compact set was observed in \cite[Remark 1.5]{FFS26}. Here we give a self-contained proof and complete the deduction that it has finite Morse index. The asymptotic expansion of \cite[Theorem 1.6]{FFS26}, which applies to these solutions by \cite[Remark 1.5]{FFS26}, shows that the LWW solution also has finite total mean curvature, so that Theorem \ref{thm:main} yields $\ind(u)\le C(n)\int_\G H^{n-1}\,d\s$ for all $n\geq 3$. The exact value of its Morse index remains an open problem. In accordance with what is known about the double hairpin solution in $2D$ (see \cite{BK24, BK26_bif}), it is natural to conjecture that  this higher-dimensional analogue has
\begin{enumerate}[label=(\roman*)]
\item Morse index  one;
\item all its bounded Jacobi fields generated by the translation and the scaling invariance of \eqref{FBP}.
\end{enumerate}
\end{rem}

\medskip

\noindent\textbf{Organization.} Theorem \ref{thm:stableoutside} is proved in Section \ref{sec:stableoutside}.  In Section \ref{sec:Steklov} we present the standard construction of the semigroup for the weighted Dirichlet-to-Neumann operator $L=\frac{1}{H}\L$ on the truncated domain $\O\cap B_R$, as well as its corresponding integral ``heat" kernel.  In Section \ref{sec:LiYau} we carry out the Li--Yau argument, which bounds the number of eigenvalues of $L$ below $1$ in terms of $\int_{\G\cap B_R}H^{n-1}$, uniformly in $R$. Section \ref{sec:3D} is devoted to the proof of Theorem \ref{thm:3D}. The Sobolev and trace inequalities on one-phase domains used throughout are proved in Appendix \ref{app:Sobolev}.

\section{Finite index and stability outside a compact set}\label{sec:stableoutside}

In this section we give the proof of Theorem \ref{thm:stableoutside}, the equivalence between finite Morse index, stability outside a compact set and the existence of a positive Jacobi field outside a large ball.

\begin{proof}[Proof of Theorem \ref{thm:stableoutside}]
In the case of a connected positive phase $\O$, the implications (a) $\Rightarrow$ (b)  $\Rightarrow$ (c) are contained in \cite[Proposition 3.4]{BK24}. They continue to hold in the general case, since we can restrict to each connected component $\O_i$ of $\O$ and use that
\begin{itemize}
\item every finite-dimensional subspace of $C^1_c(\ol\O)$ is supported in a ball, which meets only finitely many of the $\ol{\O_i}$;
\item the variation form $Q$ is local and splits as the orthogonal sum of the second variations $Q_i$ of $u_i=u\chrc{\O_i}$.
\end{itemize}

Assume now the validity of (c): that there exists a positive Jacobi field $h\in C^\infty(\ol{\O}\setminus\ol{B_\r})$ for some $\rho>0$:
\begin{equation}\label{eq:Jacobi}
h>0 \ \text{ in } \ol{\O}\setminus\ol{B_\r},\qquad \D h=0 \ \text{ in } \O\setminus\ol{B_\r},\qquad \de_\nu h=Hh\ \text{ on } \G\setminus\ol{B_\r}.
\end{equation}
We aim to show that $\ind(u)<\infty$.

By \cite[Lemma 3.2]{BK24}, we can find $R>\r$ such that $\de B_R$ does not meet $\G$ or meets it transversally, and let
\[
A:=\O\cap B_R, \qquad E:=\O\setminus\ol{B_R}, \qquad S:=\O\cap\de B_R.
\]
By transversality, $A$ is a bounded Lipschitz open set with finitely many components (smooth, if $\de B_R\cap\G=\emptyset$) and $\ol S=\ol{\O}\cap\de B_R$ is a compact subset of $\ol{\O}\setminus\ol{B_\r}$, on which $h$ is smooth and positive.

Let $\f\in C^1_c(\ol{\O})$. Given that $h>0$ in $\ol{\O}\setminus \ol{B_\rho}\supset \ol{E}$, we can express $|\n \f|^2$ using $\D h=0$ as 
\[
|\n\f|^2=h^2|\n\frac{\f}{h}|^2+\div\Big(\frac{\f^2}{h}\n h\Big)\quad\text{in }E .
\]
The vector field $\f^2h^{-1}\n h$ is $C^1$ on $\ol E$ with compact support, so applying the divergence theorem in $E$ and \eqref{eq:Jacobi} yields
\[
\int_E|\n\f|^2 \, dx-\int_{\G\setminus B_R} H\f^2 \, d\s=\int_Eh^2 \Big|\n\frac{\f}{h}\Big|^2 dx - \int_S\frac{\de_r h}{h}\,\f^2 \, d\s,
\]
as the outer unit normal to $E$ at $S$ is $-\de_r$. Adding $\int_A |\n\f|^2 -\int_{\G\cap B_R} H\f^2$, we obtain
\begin{equation}\label{eq:splitQ}
Q(\f ,\f;\R^n)=q_A(\f|_A)+\int_E h^2 \Big|\n\frac{\f}{h}\Big|^2dx\ \geq  q_A(\f|_A),
\end{equation}
where, for $v\in H^1(A)$ (with traces on $\de A$),
\[
q_A(v):=\int_A|\n v|^2 \, dx-\int_{\G\cap B_R} Hv^2 \, d\s - \int_S \frac{\de_r h}{h} v^2 \, d\s.
\]

We now claim that $q_A$ has finite index. Let $m:=\max\{\max_{\G\cap\ol{B_R}}|H|,\ \max_{\ol S}|\n h|/h\}<\infty$. Since $A$ is a bounded Lipschitz domain, there exists $M>0$ sufficiently large such that 
$$\|v\|^2_{L^2(\de A)}\leq\frac{1}{2m}\|\n v\|^2_{L^2(A)} + \frac{M}{m}\|v\|^2_{L^2(A)} \quad \text{for }v\in H^1(A).$$ Hence,
\[
q_A(v)\geq\frac{1}{2}\int_A|\n v|^2 \, dx - M\int_A v^2 \, dx \qquad \text{for all } v\in H^1(A).
\]
Let $\m_1\le\m_2\le\ldots\to\infty$ be the Neumann eigenvalues of $-\D$ on $A$, with $L^2(A)$-orthonormal eigenbasis $\{e_j\}\subset H^1(A)$, and let $N:=\#\{j:\m_j<2M\}<\infty$. If $V\subseteq H^1(A)$ is a subspace with $\dim V>N$, there is $v\in V\setminus\{0\}$ orthogonal to $e_1,\ldots,e_N$, and then $\int_A|\n v|^2\geq 2M\int_Av^2$, i.e.\ $q_A(v)\geq0$. Thus, every subspace on which $q_A$ is negative definite has dimension at most $N$. 

Finally, let $W\subseteq C^1_c(\ol{\O})$ be a subspace on which $Q$ is negative definite. If $\f\in W$ and $\f|_A=0$, then $\f=0$ on $\ol S$ and \eqref{eq:splitQ} gives $Q(\f)=\int_Eh^2|\n(\f/h)|^2\geq0$, so $\f=0$. Hence the restriction $\f \mapsto \f|_A$ is injective on $W$, and by \eqref{eq:splitQ}, $q_A$ is negative definite on its image. Therefore, $\dim W\le N$, so $\ind(u) \leq  N<\infty$.
\end{proof}

\section{The weighted Steklov problem and its heat kernel}\label{sec:Steklov}

In this section we will construct the semigroup associated to the weighted Dirichlet-to-Neumann operator $\frac{1}{H}\L $ on the free boundary for harmonic functions on the truncated domains $\O_R:=\O\cap B_R$, having $0$ Dirichlet condition on $S_R:=\O\cap \de B_R$. We will then identify the corresponding integral ``heat" kernel. The constructions are standard and follow \cite{AtE11, AtE12}. We have included them for the reader's benefit, since the references do not quite cover our setting, in which the operator comes with weight $1/H$ and $\O_R$ has edges along $\de\O\cap\de B_R$ where the boundary condition is mixed.

In this section as well as the next Section \ref{sec:LiYau}, we fix a radius $R>0$ such that $\de B_R$ either doesn't meet the free boundary $\G$, or intersects it transversally (this occurs for a.e.\ $R>0$ by Sard's theorem); we set $\G_R:=\Gamma \cap B_R \neq\emptyset$ and assume that
\begin{equation}\label{eq:Hbounds}
H\in C^\infty(\G\cap B_R) \text{ is positive on } \ol{\G_R}, \text{ so that}\quad 0<a_R \leq  H \leq  b_R<\infty \ \text{ on } \G_R,
\end{equation}
for some positive constants $a_R\leq b_R$. We note that \emph{no other property of $H$ is used in Sections \ref{sec:Steklov} and \ref{sec:LiYau}}. Everything holds verbatim if $H$ is replaced, both in $Q$ and in the analysis below, by any function satisfying \eqref{eq:Hbounds}. The general case $H\geq 0$ will be obtained as a limit of $H_\e:=H+\e$ as $\e\searrow 0$.

Let $\HG$ be the closure of $C^1_c(\ol{\O}\cap B_R)$ in $H^1(\O_R)$, and set
\[
\E(\f,\psi):=\int_{\O_R} D \f \cdot D\psi\,dx, \qquad \E(\f):=\E(\f,\f).
\]
Then $\E$ defines an inner product on $H^1_\G(\O_R)$, whose induced norm is equivalent to the $H^1_\G$-norm. We will study the \emph{weighted Steklov eigenvalue problem}
\begin{equation}\label{eq:eigStek}
\left
\{\begin{aligned}
-\D w &= 0 && \text{in } \O_R,\\
\frac{1}{H}\de_\nu w & = \l w && \text{on } \G_R, \\
w & = 0 \quad && \text{on } S_R,
\end{aligned}
\right.
\end{equation}
whose eigenfunctions arise as weak solutions $w\in \HG$ of
\begin{equation}\label{eq:weakStek}
\E(w, \f)  = \l \la \Tr w, \Tr\f \ra_H \quad \text{for all } \f \in \HG,
\end{equation}
where $\Tr:H^1_\G(\O_R)\to L^2(\G_R)$ denotes the trace operator and
\[
 \la \f_1, \f_2 \ra_H :=\int_{\G_R}H\f_1 \f_2\, d\s.
\]
We write $\LH:=L^2(\G_R, H d\s)$; by \eqref{eq:Hbounds} its norm is equivalent to that of $L^2(\G_R,\s)$. Thus, by standard Sobolev space theory, $\Tr:H^1_\G(\O_R)\to \LH$ is a compact operator. We also note that 
$$Q(\f,\f;\R^n)=\E(\f)-\|\Tr\f\|_{H}^2 \quad \text{for } \f\in C^1_c(\ol{\O}\cap B_R)$$ and we use the right-hand side to define $Q(\f,\f)$ for all $\f\in\HG$, which is continuous on $\HG$ by the continuity of the trace. Let
\[
V^0:=\ker\Tr=\{\f\in\HG:\ \Tr\f=0\},\qquad \mathcal{W}:=(V^0)^{\perp_\E}.
\]
The spectral theory for symmetric bilinear forms yields:
\begin{prop}\label{prop:spectral}
There exist $0<\l_1 \leq \l_2 \leq \ldots \leq \l_k \leq \ldots$ with $\l_k\to\infty$ and $w_k=w_{k,R}\in\mathcal{W}\cap C^{\infty}(\O_R\cup \G_R)$ such that:
\begin{enumerate}[label=(\alph*)]
\item each $w_k$ satisfies \eqref{eq:weakStek} with $\l=\l_k$;
\item the traces $g_k:=\Tr w_k$ form an orthonormal basis of $\LH$, and $\{\l_k^{-1/2}w_k\}_k$ is an $\E$-orthonormal basis of $\mathcal{W}$; in particular $\E(w_k,w_j)=\l_k\d_{kj}$;
\item for $g\in\LH$ we have $g\in\Tr(\HG)$ if and only if $\sum_k\l_k\la g,g_k\ra_H^2<\infty$; in that case $\H g:=\sum_k\la g,g_k\ra_H\,w_k$ \textup{(}convergent in $\HG$\textup{)} is the unique element of $\mathcal{W}$ with trace $g$ (the harmonic extension of $g$).
\end{enumerate}
\end{prop}
\begin{proof}
By the Riesz representation theorem there is a bounded linear operator $\mathcal{K}:\HG\to\HG$ with $\E(\mathcal{K}\f,\psi)=\la\Tr\f,\Tr\psi\ra_H$ for all $\f,\psi\in\HG$. It is symmetric, nonnegative, compact because $\Tr$ is compact, and $\ker \mathcal{K}=\ker\Tr=V^0$. By the spectral theorem for compact self-adjoint operators on the separable Hilbert space $(\HG,\E)$ \cite[Theorem 6.11]{Bre11}, $\mathcal{W}=(\ker \mathcal{K})^\perp$ has an $\E$-orthonormal basis $\{v_k\}$ of eigenvectors, $\mathcal{K}v_k=\m_kv_k$, with $\m_1\geq\m_2\geq\ldots>0$ and $\m_k\to0$ if there are infinitely many. Since $\Tr(\HG)=\Tr(\mathcal{W})$ is dense in the infinite dimensional space $\LH$, $\mathcal{W}$ is infinite dimensional. Set $\l_k:=\m_k^{-1}$ and $w_k:=\l_k^{1/2}v_k$. Then $\E(w_k,\psi)=\l_k\E(\mathcal{K}w_k,\psi)=\l_k\la\Tr w_k,\Tr\psi\ra_H$, which is (a), and $\la g_k,g_j\ra_H=\E(\mathcal{K}w_k,w_j)=\m_k\E(w_k,w_j)=\d_{kj}$. The functions $w_k\in H^1_\G(\O_R)$ are  the weak solutions to  \eqref{eq:eigStek} and since $\G_R$ is smooth, the elliptic regularity theory for the Neumann problem implies that $w_k\in C^\infty(\O_R\cup \G_R)$. 

To see that $\{g_k\}$ is complete, let $g\in\LH$ be orthogonal to all $g_k$. Every $\f\in\HG$ decomposes as $\f=\f^0+\sum_kb_kw_k$ with $\f^0\in V^0$ and the series converging in $\HG$; by continuity of $\Tr$, $\Tr\f=\sum_kb_kg_k$, so $\la g,\Tr\f\ra_H=0$. By density of $\Tr(\HG)$, $g=0$. This proves (b), and also shows $b_k=\la\Tr\f,g_k\ra_H$ and
\begin{equation}\label{eq:Edecomp}
\E(\f)=\E(\f^0)+\sum_k\l_k\la\Tr\f,g_k\ra_H^2,\qquad \|\Tr\f\|_H^2=\sum_k\la\Tr\f,g_k\ra_H^2 .
\end{equation}
Part (c) follows from \eqref{eq:Edecomp}: if $\sum\l_kc_k^2<\infty$ then $\sum c_kw_k$ converges in $\HG$ and has trace $\sum c_kg_k$. Uniqueness holds since $\mathcal{W}\cap V^0=\{0\}$. 
\end{proof}

In the next lemma, we reexpress the index of $Q(\cdot, \cdot; \O_R)$ as the number of eigenvalues of the weighted Dirichlet-to-Neumann operator less than $1$.
\begin{lemma}[Index and Steklov eigenvalues]\label{lem:index}
$\ind(u;B_R)=\#\{k:\ \l_k<1\}<\infty$.
\end{lemma}
\begin{proof}
Let $N:=\#\{k:\l_k<1\}$, which is finite since $\l_k\to\infty$. For $c\in\R^N\setminus \{0\}$, by Proposition \ref{prop:spectral}(b), $Q(\sum_{k \leq  N} c_k w_k) = \sum_{k\le N} (\l_k-1) c_k^2 \leq -(1-\l_N)|c|^2 < 0$, so that $\ind(u;B_R)\geq N$. On the other hand, let $E\subseteq C^1_c(\ol{\O}\cap B_R)$ with $\dim E>N$. Then there is $\f\in E\setminus\{0\}$ satisfying the $N$ linear conditions $\la \Tr \f, g_k\ra_H=0$, $k \leq  N$. By \eqref{eq:Edecomp},
$Q(\f)=\E(\f^0)+\sum_{k>N} (\l_k-1)\la \Tr\f, g_k\ra_H^2 \geq 0$, so $Q$ is not negative definite on $E$.
\end{proof}

\begin{rem}
For the component of $\O_R$ containing a given point, our \cite[Theorem 2.5]{BK24} identifies the index with the number of negative eigenvalues of the Robin problem $-\D \f = \m \f$ in $\O_R$, $\de_\nu \f = H\f$ on $\G_R$, $\f=0$ on $S_R$. Lemma \ref{lem:index} is the Steklov counterpart: both count the dimension of a maximal negative space of the same form $Q$. The Steklov formulation is better suited for the upcoming heat kernel method because the relevant ``potential'' $H$ appears as a weight rather than as a potential term.
\end{rem}

In the next subsection, we  construct the semigroup associated to the weighted Dirichlet-to-Neumann operator $g\mapsto\frac{1}{H}\de_\nu(\H g)$ on $\G_R$ (with the Dirichlet condition on $S_R$).

\subsection{The Steklov heat equation}
For $g\in\LH$ and $t\geq0$ we set
\begin{equation}\label{eq:Pt}
P_tg:=\sum_ke^{-\l_kt}\la g,g_k\ra_H\,g_k .
\end{equation}
By Proposition \ref{prop:spectral}, $h(t):=P_tg$ is the solution, obtained by separation of variables, of the heat equation associated with \eqref{eq:eigStek}: its harmonic extension $\H h(t)$ satisfies, formally,
\[
\D [\H h(t)]=0 \ \text{ in } \O_R,\qquad \de_t h=-\frac{\de_\nu}{H} [\H h(t)] \  \text{ on } \G_R, \qquad \H h(t)=0\ \text{ on } S_R, \qquad h(0)=g .
\]
The precise statement is the following.

\begin{lemma}\label{lem:heateq}
Let $g\in\LH$, $c_k:=\la g,g_k\ra_H$ and $h(t):=P_tg$.
\begin{enumerate}[label=(\alph*)]
\item The map $t\mapsto h(t)$ is continuous from $[0,\infty)$ to $\LH$ with $h(0)=g$, and $C^1$ on $(0,\infty)$ with $h'(t)=-\sum_k\l_ke^{-\l_kt}c_kg_k$. For $t>0$, $h(t)\in\Tr(\HG)$, $\H h(t)=\sum_ke^{-\l_k t}c_kw_k$ (convergent in $\HG$), and
\begin{equation}\label{eq:weakheatgen}
\E(\H h(t),\f)=-\la h'(t),\Tr\f\ra_H\qquad\text{for all }\f\in\HG .
\end{equation}
\item $t\mapsto\|h(t)\|_H$ is nonincreasing; in particular $\|P_tg\|_H \leq \|g\|_H$.
\item \textup{(Weak maximum principle)} If $g\geq 0$ $\s$-a.e.\ on $\G_R$, then $P_tg\geq 0$ $\s$-a.e.\ on $\G_R$ for every $t\geq0$.
\end{enumerate}
\end{lemma}
\begin{proof}
(a) and (b) follow from Proposition \ref{prop:spectral} by elementary manipulations of the series: $\|h(t)-g\|_H^2=\sum_k(1-e^{-\l_kt})^2c_k^2\to0$ as $t\downarrow 0$ by dominated convergence. For $t\geq t_0>0$ the series for $h'$ and for $\H h$ are dominated termwise by $\sup_{\l>0}(\l e^{-\l t_0})\,|c_k|$ in $\LH$ and by $\sup_{\l>0}(\l^{1/2}e^{-\l t_0})\,|c_k|$ in the $\E$-orthonormal system $\{\l_k^{-1/2}w_k\}$, respectively, so that \eqref{eq:weakheatgen} follows from Proposition \ref{prop:spectral}(a): $$\E(\H h(t),\f)=\sum_ke^{-\l_kt}c_k\l_k\la g_k,\Tr\f\ra_H.$$ Finally, $\|h(t)\|^2_H=\sum_ke^{-2\l_kt}c_k^2$ is nonincreasing.

We prove (c) by testing the equation with the negative part $w^-:=\max(-w,0)\in H^1_\G(\O_R)$ of $w=w(t):=\H h(t)$. By part (a), $F(t):=\frac{1}{2}\|h(t)^-\|^2_{\LH(\G_R)}$ is continuous on $[0,\infty)$ and $C^1$ on $(0,\infty)$ with $F'(t)=- \la h'(t), h(t)^-\ra_H$ for $t>0$. Using \eqref{eq:weakheatgen} with $\f=w^-$, we get 
\[
F'(t)=-\la h'(t),\Tr(w^-)\ra_H=\E(w,w^-)=-\int_{\O_R}|\n (w^-)|^2\,dx \leq 0 .
\]
Since $F\geq0$ and $F(0)=\frac{1}{2}\|g^-\|^2_{\LH(\G_R)}=0$, we get $F\equiv0$, i.e.\ $h(t)\geq 0$ $\s$-a.e.\ for every $t\ge 0$.
\end{proof}

\subsection{Growth of the Steklov eigenvalues}
To make sure that the heat kernel exists, we will need the qualitative fact that $\sum_ke^{-\l_kt}<\infty$ for every $t>0$. We prove it by the classical comparison with the Dirichlet eigenvalues of a cube. 

\begin{lemma}[Weyl-type bound]\label{lem:Weyl}
There is $C_R<\infty$ such that $\#\{k:\l_k \leq \l\} \leq  C_R(1+\l)^n$ for all $\l\geq0$. Consequently $\l_k\geq (k/C_R)^{1/n}-1$, and
\[
\sum_k\l_k^m\,e^{-\l_kt}<\infty\qquad\text{for all } m\geq0,\ t>0 .
\]
\end{lemma}
\begin{proof}
Set $V_\l:=\mathrm{span}\{w_k:\l_k \leq \l\}\subset \HG$ and $N:=\dim V_\l$. For $w=\sum c_kw_k\in V_\l$, Proposition \ref{prop:spectral}(b), \eqref{eq:Hbounds} and the $L^2$ trace inequality \eqref{prop:trace:L2:eq} (with a Lipschitz bound $L=1$) give
\[
\E(w)=\sum\l_kc_k^2 \leq \l\|\Tr w\|_H^2 \leq  \l b_R\|\Tr w\|^2_{L^2(\G_R)} \leq  2 b_R\l\,\|w\|_{L^2(\O_R)}\E(w)^{1/2},
\]
so that $\E(w) \leq (2 b_R\l)^2\|w\|^2_{L^2(\O_R)}$. Now extend any $w \in V_\l$ to an $H^1_0(\mathcal{Q})$-function on the cube $\mathcal{Q}:=[-R-1,R+1]^n\supset \O_R$ (see \cite[Section 5.4]{Eva10}). We see that for all $w\in V_\l$,
\[
\int_\mathcal{Q}|\n\bar{w}|^2\,dx \leq  C_E \int_{\O_R} \left(|\n w|^2 + w^2\right) \, dx  \leq  \nu\int_\mathcal{Q}\bar{w}^2\,dx,\qquad \nu:=C_E\big((2b_R\l)^2+1\big).
\]
Let $\m_1 \leq \m_2 \leq \ldots$ be the Dirichlet eigenvalues of $-\D$ in $\mathcal{Q}$, which are $(\pi/(2R+2))^2|\a|^2$, $\a\in\N^n$. If $N$ were larger than $N':=\#\{i:\m_i \leq \nu\}$, there would be an extension $\bar{v}\in H_0^1(\mathcal{Q})$ of $v\in V_\l$, that is $L^2(\mathcal{Q})$-orthogonal to the first $N'$ eigenfunctions, and expanding $\bar{v}\in H^1_0(\mathcal{Q})$ in the eigenbasis would give $\int_\mathcal{Q}|\n \bar{v}|^2\geq\m_{N'+1}\int_\mathcal{Q} \bar{v}^2>\nu\int_\mathcal{Q} \bar{v}^2$, a contradiction. Hence
\[
N \leq \#\{\a\in\N^n:\ (\pi/(2R+2))^2|\a|^2 \leq \nu\} \leq \Big(\frac{(2R+2)\sqrt{\nu}}{\pi}\Big)^n \leq  C_R(1+\l)^n .
\]
The remaining claims follow: if $\l_k=\l$, then $k \leq  C_R(1+\l)^n$ and $$\sum_k\l_k^me^{-\l_kt} \leq  C\sum_k e^{-\l_kt/2} \leq  Ce^{t/2}\sum_ke^{-tk^{1/n}/(2C_R^{1/n})}<\infty.$$
\end{proof}

We have laid down the  basic theory necessary to define the heat kernel of the semigroup $P_t$, which we now proceed to do.

\subsection{The heat kernel}
The heat kernel, i.e.\ the integral kernel of $P_t$ with respect to $H\,d\s$, extended harmonically in both variables, is given by
\begin{equation}\label{eq:heatker}
K_t(x,y;R)=\sum_{k=1}^\infty e^{-\l_k t} w_{k,R}(x)w_{k,R}(y), \quad \text{for } x,y\in \O_R\cup\G_R.
\end{equation}
We drop $R$ from the notation and write $K_t(x,\cdot)$ for the function $y\mapsto K_t(x,y)$.

\begin{lemma}\label{lem:heatkernel}
There is a $\s$-null set $\mathcal{N}\subseteq\G_R$ such that, with $X:=\O_R\cup(\G_R\setminus\mathcal{N})$, the following hold for every $t>0$.
\begin{enumerate}[label=(\alph*)]
\item For all $x,y\in X$ the series \eqref{eq:heatker} converges absolutely, with  $K_t(x,y)=K_t(y,x)$. Furthermore, $K_t(x,y)\geq 0$ for $\s\times\s$-a.e. $(x,y)\in \G_R\times \G_R$, and for $g\in\LH$,
\[
P_tg(x)=\int_{\G_R}K_t(x,y)g(y)H(y)\,d\s_y \quad \text{for } \s\text{-a.e. } x\in \G_R.  
\]
\item For every $x\in X$, the series \eqref{eq:heatker} converges in $\HG$ as a function of $y$; its sum $K_t(x,\cdot)$ belongs to $\mathcal{W}$ (so it is harmonic in $\O_R$ and vanishes on $S_R$ in the sense of $\HG$), its trace $\Tr K_t(x,\cdot)$ is the restriction of $K_t(x,\cdot)$ to $\G_R\setminus\mathcal{N}$, and
\begin{equation}\label{eq:energyK}
\int_{\O_R}|\n_yK_t(x,y)|^2\,dy=\E(K_t(x,\cdot))=\sum_k\l_ke^{-2\l_kt}w_k(x)^2<\infty .
\end{equation}
\item For every $x\in X$, the map $t\mapsto K_t(x,\cdot)$ is $C^1$ from $(0,\infty)$ into $\HG$, with
\[
\de_tK_t(x,\cdot)=-\sum_k\l_ke^{-\l_kt}w_k(x)w_k ,
\]
and for all $\f\in\HG$
\begin{equation}\label{eq:weakheat}
\int_{\O_R}\n_yK_t(x,y)\cdot\n\f(y)\,dy=-\int_{\G_R}\de_tK_t(x,y)\,\Tr\f(y)\,H(y)\,d\s_y .
\end{equation}
\end{enumerate}
\end{lemma}
Identity \eqref{eq:weakheat} is the weak formulation of the ``heat" equation for the weighted Dirichlet-to-Neumann operator: for every $t>0$ and $x\in X$,
\begin{align*}
\D_y K_t(x,y;R) &= 0 \quad \text{for } y\in \O_R, \qquad K_t(x,y;R)=0 \quad \text{for } y\in S_R,\\
\de_t K_t(x,y;R) &=- \frac{1}{H(y)} \de_{\nu_y} K_t(x,y;R), \quad \text{for } y\in \G_R.
\end{align*}

\begin{proof}
For $m,j\in\N$, Lemma \ref{lem:Weyl} and orthonormality give
\[
\int_{\G_R}\sum_k\l_k^me^{-\l_k/j}g_k^2\,H\,d\s=\sum_k\l_k^me^{-\l_k/j}<\infty.
\]
Hence the set $\mathcal{N}$ of $x\in\G_R$ with $\sum_k\l_k^me^{-\l_k/j}g_k(x)^2=\infty$ for some $m,j$ is $\s$-null. For $x\in\O_R$, the mean value property implies $$|w_k(x)| \leq  \tilde{C}_x  \|w_k\|_{L^2(\O_R)}  \leq  C_x  \E(w_k)^{1/2}=C_x\l_k^{1/2},$$ so again $\sum_k\l_k^me^{-\l_kt}w_k(x)^2<\infty$ for all $m$ and $t>0$. Consequently, for $x\in X$, $t>0$ and $m\geq0$,
\begin{equation}\label{eq:pointwiseseries}
\sum_k\l_k^m e^{-\l_kt}w_k(x)^2<\infty .
\end{equation}

(a) Absolute convergence for $x,y\in X$ follows from \eqref{eq:pointwiseseries} with $m=0$ and the Cauchy--Schwarz inequality, and symmetry is obvious. Since $\{g_k(x)g_k(y)\}_k$ is orthonormal in $L^2(\G_R\times\G_R, H\s\times H\s)$ and $\sum_ke^{-2\l_kt}<\infty$, the series also converges in that space, and its limit coincides a.e.\ with the pointwise sum. The formula for $P_tg$ follows from \eqref{eq:Pt} (cf.\ \cite[Theorem VI.23]{RS80}). To prove the non-negativity of $K_t$ on $\G_R^2$, we just note that for any $g,\f\in \LH(\G_R)$ with $g,\f\geq 0$, $\iint K_t(x,y)\f(x)g(y)\, H(x) H(y) d\s_x d\s_y=\la P_tg,\f\ra_H\geq0$ by Lemma \ref{lem:heateq}(c), which implies $K_t\geq 0$ a.e.

(b) Fix $x\in X$. By Proposition \ref{prop:spectral}(b), $\{\l_k^{-1/2}w_k\}$ is $\E$-orthonormal, so $\sum_ke^{-\l_kt}w_k(x)w_k$ converges in $\HG$ if and only if $\sum_k\l_ke^{-2\l_kt}w_k(x)^2<\infty$, which holds by \eqref{eq:pointwiseseries}. Therefore, its sum lies in the closed subspace $\mathcal{W}$ and $\E(K_t(x,\cdot))=\sum_k\l_ke^{-2\l_kt}w_k(x)^2$, which is \eqref{eq:energyK}. By continuity of $\Tr$, its trace is $\sum_ke^{-\l_kt}w_k(x)g_k$ (convergent in $\LH$), which agrees a.e.\ with the pointwise sum $K_t(x,\cdot)|_{\G_R\setminus\mathcal{N}}$.

(c) By \eqref{eq:pointwiseseries} with $m=3$, the differentiated series converges in $\HG$ locally uniformly in $t\in(0,\infty)$, which gives the $C^1$ statement. Finally, by Proposition \ref{prop:spectral}(a), $$\E(K_t(x,\cdot),\f)=\sum_ke^{-\l_kt}w_k(x)\l_k\la g_k,\Tr\f\ra_H=-\la\Tr[\de_tK_t(x,\cdot)],\Tr\f\ra_H.$$
\end{proof}

\begin{rem}\label{rem:regularity}
With some additional work, one can show that \eqref{eq:heatker} converges in $C^\infty_{loc}$ of $(0,\infty)\times(\ol{\O}\cap B_R)^2$ and that the equations above hold classically, but we only need Lemma \ref{lem:heatkernel} for the arguments below. Also, by the weak maximum principle, $K_t(x,\cdot)\ge 0$ in $\O_R$. 
\end{rem}

\section{The Li--Yau argument}\label{sec:LiYau}
We keep the setting of Section \ref{sec:Steklov}: $R>0$ is fixed, $\G_R\ne\emptyset$, and \eqref{eq:Hbounds} holds. 
Consider
\begin{equation}\label{eq:deff}
f(t):=\sum_{k=1}^\infty e^{-2\l_k t} = \int_{\G_R} \int_{\G_R} H(x)H(y) K_t(x,y)^2 \, d\s_x d\s_y, \qquad t>0,
\end{equation}
where the equality follows from Lemma \ref{lem:heatkernel}(a) and the orthonormality of $\{g_k\times g_k\}$. By Lemma \ref{lem:Weyl}, $f(t)<\infty$ for every $t>0$ and since $\l^m e^{-2\l t}\le C_m(t_0)e^{-\l t_0}$ for $t\geq t_0>0$, $f$ is smooth on $(0,\infty)$ and may be differentiated termwise. 

\begin{prop}\label{prop:LiYau}
For every $t>0$,
\[
f(t) \leq \Big(\frac{(n-1)C_*^2}{2}\Big)^{n-1}\|H\|_{L^{n-1}(\G_R)}^{n-1}\,t^{-(n-1)},
\]
where $C_*$ is the constant from the Sobolev trace inequality \eqref{prop:trace:interpol:L2}.
\end{prop}
\begin{proof}
We will obtain a certain first-order differential inequality for $f$, which then yields the bound of the proposition.

First, we compute the derivative of $f$. By termwise differentiation, Tonelli's theorem, orthonormality of $\{g_k\}$ in $\LH$, and \eqref{eq:energyK}, we obtain
\begin{align*}
\frac{1}{2}\frac{df}{dt} =-\sum_k \l_k e^{-2\l_kt} &= -\int_{\G_R} H(x) \Big(\sum_k \l_k e^{-2\l_k t} w_k(x)^2\Big) d\s_x \\
&=- \int_{\G_R} H(x)\left(\int_{\O_R} |\n_y K_t(x,y)|^2 \, dy \right) d\s_x.
\end{align*}

We now employ the trace inequality of Proposition \ref{prop:trace:interpol}. For every $x\in X$, where $X\subset \O_R\cup \G_R$ is the subset from Lemma \ref{lem:heatkernel}, we have
\begin{equation}
\int_{\O_R} |\n_y K_t(x,y)|^2 \, dy \geq C_*^{-2} \| K_t(x,\cdot)\|^2_{L^{s}(\G_R)},\qquad s=\frac{2(n-1)}{n-2},
\end{equation}
so that
\begin{equation}\label{eq:bdingfder}
\frac{df}{dt}  \leq  - \frac{2}{C_*^2} \int_{\G_R} H(x) \| K_t(x,\cdot)\|^2_{L^{s}(\G_R)}\, d\s_x.
\end{equation}

Define $$h(t,x):=\int_{\G_R} K_t(x,y)H(y)^{\frac{n}{2}}\, d\s_y, \quad \text{for } x\in X\subset \O_R\cup \G_R
$$ 
i.e.\ $h(t,\cdot)=P_t\big(H^{\frac{n}{2}-1}\big)$ by Lemma \ref{lem:heatkernel}(a). By Lemma \ref{lem:heatkernel}, $h$ solves
\begin{equation*}
\left
\{\begin{aligned}
-\D_x h &= 0 && \text{in } (0,\infty)\times \O_R,\\
\de_t h  &=  - \frac{1}{H} \de_{\nu_{x}} h && \text{on } (0,\infty)\times \G_R, \\
h & = 0  && \text{on } (0,\infty)\times S_R, \\
h & = H(x)^{n/2-1}  && \text{on } \{0\}\times \G_R,
\end{aligned}
\right.
\end{equation*}
in the weak sense of \eqref{eq:weakheatgen}, with the initial condition being understood as $h(t,\cdot)\to H(x)^{n/2-1}$ in $\LH$ as $t\downarrow 0$. Since $K_t(x,\cdot)\geq0$ $\s$-a.e.\ for $\s$-a.e.\ $x$ by Lemma \ref{lem:heatkernel}(a), we can write $K_t^2=K_t^{\frac{2(n-1)}{n}}K_t^{\frac{2}{n}}$ and apply H\"older's inequality first in $y$ (with exponents $\frac{n}{n-2}$ and $\frac{n}{2}$) and then in $x$ with respect to $H\,d\s_x$ (with exponents $\frac{n}{n-1}$ and $n$):
\begin{align}
f(t) &=  \int_{\G_R} H(x) \left(\int_{\G_R}  K_t(x,y)^{\frac{2(n-1)}{n}} K_t(x,y) ^{2/n}  H(y)\, d\s_y\right)d\s_x \notag \\
& \leq  \int_{\G_R} H(x) \left(\int_{\G_R} K_t(x,y)^{\frac{2(n-1)}{n-2}} \, d\s_y\right)^{\frac{n-2}{n}} \left(\int_{\G_R} K_t(x,y)H(y)^{\frac{n}{2}}\, d\s_y\right)^{2/n}\, d\s_x \notag \\
&   \leq  \left(\int_{\G_R} H(x)  \left(\int_{\G_R} K_t(x,y)^{\frac{2(n-1)}{n-2}} \, d\s_y\right)^{\frac{n-2}{n-1}}d\s_x\right)^{\frac{n-1}{n}} \left(\int_{\G_R} H(x)  h(t,x)^2 d\s_x\right)^{1/n} \notag \\
& = \left( \int_{\G_R} H(x) \| K_t(x,\cdot)\|^2_{L^{\frac{2(n-1)}{n-2}}(\G_R)}\, d\s_x\right)^{\frac{n-1}{n}} \left(\int_{\G_R} H(x)  h(t,x)^2 d\s_x\right)^{1/n}. \label{eq:bdingf}
\end{align}
Now, by the fact that $\|P_t g\|_H$ is nonincreasing in $t$ (Lemma \ref{lem:heateq}(b)), we get
\begin{equation}\label{eq:bdingthird}
\int_{\G_R} H(x)  h(t,x)^2 d\s_x  \leq  \int_{\G_R} H(x) h(0,x)^2 \, d\s_x = \int_{\G_R} H^{n-1} \, d\s_x = \|H\|_{L^{n-1}(\G_R)}^{n-1}.
\end{equation}

Finally, we obtain the differential inequality. Combining \eqref{eq:bdingf} and \eqref{eq:bdingthird} yields:
\[
\int_{\G_R} H(x) \| K_t(x,\cdot)\|^2_{L^{s}(\G_R)}\, d\s_x\geq \Big(f(t)\,\|H\|_{L^{n-1}(\G_R)}^{-\frac{n-1}{n}}\Big)^{\frac{n}{n-1}}=\frac{f(t)^{\frac{n}{n-1}}}{\|H\|_{L^{n-1}(\G_R)}},
\]
and then \eqref{eq:bdingfder} gives
\begin{equation*}
f'(t)  \leq   -\frac{2}{C_*^2 \|H\|_{L^{n-1}(\G_R)}}\, f(t)^\frac{n}{n-1},
\end{equation*}
which, since $f>0$, is equivalent to
\begin{equation}
\frac{d}{dt} \left(f(t)^{-\frac{1}{n-1}}\right) \geq \frac{2}{(n-1)C_*^2 \|H\|_{L^{n-1}(\G_R)}}.
\end{equation}
Integrating over $(\t,t)$, using $f(\t)^{-\frac{1}{n-1}}\geq0$ and then letting $\t\downarrow0$, we obtain
\begin{equation}
f(t)^{-\frac{1}{n-1}} \geq \frac{2t}{(n-1)C_*^2 \|H\|_{L^{n-1}(\G_R)}} \quad \Longrightarrow \quad f(t) \leq  \Big(\frac{(n-1)C_*^2}{2}\Big)^{n-1} \|H\|_{L^{n-1}(\G_R)}^{n-1} t^{1-n}.
\end{equation}
\end{proof}

\begin{coro}\label{coro:localindex}
The Morse index of $u$ in the ball $B_R$ is bounded by $$\ind(u;B_R) \leq  (e\,C_*^2)^{n-1}\displaystyle\int_{\G\cap B_R}H^{n-1}\,d\s.$$
\end{coro}
\begin{proof}
By Lemma \ref{lem:index}, the number $N=\ind(u; B_R)$ is the number of eigenvalues $\l_k< 1$. Now, the estimate in Proposition \ref{prop:LiYau} allows us to bound
\[
\ind(u; B_R)=N  \leq  \sum_{k=1}^N e^{2t(1-\l_k)}  \leq  e^{2t} f(t)  \leq  e^{2t}\Big(\frac{(n-1)C_*^2}{2t}\Big)^{n-1} \|H\|_{L^{n-1}(\G_R)}^{n-1}  \quad \text{for every } t>0.
\]
Choosing $t=\frac{n-1}{2}$ gives the claim.
\end{proof}

\begin{proof}[Proof of Theorem \ref{thm:main}]
Let $u$ be a global classical solution in $\R^n$, $n\geq 3$. Recall that by \cite[Proposition A.5]{KW24}, $|\n u| \leq L=1$ in $\O$. The mean curvature of $\G$, $H = \de_\nu(|\n u|^2/2) \geq 0$. 

Fix $R>0$ with $\G_R\neq\emptyset$ (otherwise $\ind(u;B_R)=0$), such that $\de B_R$ doesn't meet $\G$ or intersects it transversally, and let $\e>0$. Since $H$ is smooth on $\G$, the function $H_\e:=H+\e$ satisfies \eqref{eq:Hbounds}. Define $$Q_\e(\f,\f):=\int_\O|\n\f|^2-\int_\G H_\e\f^2\,d\s.$$ Then $Q\geq Q_\e$ on $C^1_c(\ol{\O}\cap B_R)$, so $\ind(u; B_R)$ is less than or equal to the index $\ind_{Q_\e, R}$ of $Q_\e$ on $C^1_c(\ol{\O}\cap B_R)$. Applying Sections \ref{sec:Steklov}--\ref{sec:LiYau} with $H_\e$ in place of $H$, Corollary \ref{coro:localindex} entails
\[
\ind(u;B_R)  \leq  \ind_{Q_\e, R}  \leq  (e\,C_*^2)^{n-1}\int_{\G_R}(H+\e)^{n-1} \, d\s.
\]
Letting $\e\downarrow 0$ gives $\ind(u;B_R) \leq  (e\,C_*^2)^{n-1} \|H\|_{L^{n-1}(\G)}^{n-1}$. Since a.e. $R>0$ is such a regular value, we can extend the bound for any $R>0$  by the monotonicity of the index. As the estimate is uniform, monotonicity again gives us the conclusion $\ind(u) \leq  (e\,C_*^2)^{n-1}\|H\|_{L^{n-1}(\G)}^{n-1}$.
\end{proof}

\begin{rem}[An abstract alternative]\label{rem:FLS}
Theorem \ref{thm:main} can also be deduced from the abstract Cwikel--Lieb--Rozenblum inequality of Frank, Lieb and Seiringer \cite[Theorem 2.1]{FLS10}, by treating $H$ as a potential rather than as a weight. Let $\Ds$ be the completion of $C^1_c(\ol{\O})$ in the norm $\|\n \f\|_{L^2(\O)}$, and let $\mathcal{A}_\G[g]:=\min\{\int_\O |\n\f|^2: \f \in \Ds, \f|_\G=g\}$ be the Dirichlet-to-Neumann form of $\O$ on $L^2(\G,\s)$. Then $Q(\f,\f) \geq \mathcal{A}_\G [\f|_\G] - \int_\G H\f^2\,d\s$, so $\ind(u)$ is at most the number of negative eigenvalues of $\L_\G-H$, where $\L_\G$ is the Dirichlet-to-Neumann operator associated with $\mathcal{A}_\G$. The form $\mathcal{A}_\G$ is closed, satisfies the Beurling--Deny conditions and, by \eqref{prop:trace:interpol:L2}, the Sobolev inequality $$\mathcal{A}_\G[g]\geq C_*^{-2}\|g\|^2_{L^{2(n-1)/(n-2)}(\G)}.$$ These are exactly the hypotheses of \cite[Theorem 2.1]{FLS10} with $\k=n-1$ and $S=C_*^{-2}$, which yields $\ind(u) \leq  e^{n-2}C_*^{2(n-1)}\int_\G H^{n-1}\,d\s$, a slightly better constant.
\end{rem}

\section{Finite index implies finite total mean curvature in $\R^3$}\label{sec:3D}
 
In this section, we will be concerned with global classical solutions $u:\R^n\to [0,\infty)$ of finite Morse index and the goal is to show that when $n=3$, $u$ has finite total mean curvature. 

A finite Morse index global classical solution is stable outside a compact set (\cite[Proposition 3.4]{BK24}), i.e.\ in $\R^n\setminus \ol{B_\r}$ for some $\r>0$. Given that the rescaling $u\mapsto u(\r x)/\r$ preserves the FBP, the Morse index and the scale-invariant total mean curvature $\int_\G H^{n-1}\,d\s$, we may assume (by recentering and rescaling) that
\begin{equation}\label{eq:soc}
0\in \FB(u) \quad \text{and}\quad u \text{ is stable in } \R^n\setminus\ol{B_1}.
\end{equation}
Recall that $|\n u| \leq 1$ in the positive phase $\O$ and $H\geq0$ on $\G$. As a consequence of the gradient bound, the divergence theorem gives the area bound
\begin{equation}\label{eq:area}
\s(B_r\cap \G) = \int_{B_r \cap \G} -\de_\nu u \, d\s =  \int_{B_r\cap \O} -\D u \, dx + \int_{\de B_r \cap \O} \de_r u \, d\s \leq \s(\de B_r)= \s(\de B_1) r^{n-1}.
\end{equation}

We write
\[
\Theta:=|D^2u|\quad\text{on }\ol{\O} ,
\]
and, for $p\in\G$, we denote by $\k_1,\ldots,\k_{n-1}$ the eigenvalues of $D^2u(p)$ restricted to $T_p\G$; these are the principal curvatures of $\G$ at $p$ for the orientation in which $H=\sum_i\k_i$ (see \eqref{eq:D2uonG} below). For $n=3$, $K_\G:=\k_1\k_2$ is the Gauss curvature of $\G$. All constants $C$ in this section may depend on $u$.

We also recall the nondegeneracy bound for stable solutions of \eqref{FBP}:
\begin{prop}[\cite{KW24}]\label{prop:KW} There is $c_0=c_0(n)>0$ such that if $u$ is a stable classical solution of \eqref{FBP} in $B_2$, then for every $x\in \FB(u)\cap B_{1/2}$, $r\in (0,1/2)$, 
\begin{equation}\label{prop:KW:nondeg}
\sup_{B_r(x)} u \geq \dashint_{\de B_r(x)} u \geq c_0 r. 
\end{equation}
\end{prop}
 
We will show that when $n=3$, a solution satisfying \eqref{eq:soc}, enjoys the natural Hessian decay  $\Theta(x) = O(|x|^{-1})$.
\subsection{Decay of the Hessian}
The natural Hessian decay is based on the fact that stability implies local curvature estimates in the dimensions where the stable Bernstein theorem for the one-phase FBP holds: 
\begin{equation}\label{eq:bern}
\text{If } v:\R^n \to [0,\infty) \text{ is a global classical solution of \eqref{FBP} that is stable, then } \FB(v) \text{ is flat}.  \tag{BT}
\end{equation}
The rigidity theorem \eqref{eq:bern} is currently known to hold in dimensions $n=2$ (\cite{KW24}), $n=3$ (\cite{CFFS25}) and was recently announced to hold all the way up to dimension $n= 6$ (\cite{FR-Serra26-Bern4D, longzhou26}). The local curvature estimate then follows by a blow-up (point-picking) argument, using the nondegeneracy of stable solutions and \eqref{eq:bern}:

\begin{prop}[cf.\ Theorem 1.2 in \cite{KW24}]\label{prop:curvbd}
Assume that the stable Bernstein theorem \eqref{eq:bern} holds in dimension $n$. If $v$ is a stable classical solution of \eqref{FBP} in $D=B_1\subset\R^n$, then 
\[
|D^2v| \leq  C\qquad\text{in }\{v>0\}\cap B_{1/2},
\]
for some constant $C=C(n)>0$.
\end{prop}
On the free boundary $\FB(v)$, the Hessian $|D^2v|^2=|A|^2+H^2$ bounds the magnitude $|A|$ of the second fundamental form; in particular, the curvature estimate controls $|A|$ on $\FB(v)\cap B_{1/2}$. 

Armed with this, we show that every solution $u$, satisfying \eqref{eq:soc}, has the natural Hessian decay at infinity.

\begin{lemma}[Decay of the Hessian]\label{lem:decay}
Assume that \eqref{eq:bern} is valid in dimension $n\geq 2$ and let $u:\R^n\to [0,\infty)$ satisfy \eqref{eq:soc}. Then there is $C_0<\infty$ such that
\begin{equation}\label{lem:decay:eq}
\Theta(x) = |D^2u(x)| \leq  \frac{C_0}{1+|x|}\qquad\text{for all } x\in\ol{\O}.
\end{equation}
In particular, \eqref{lem:decay:eq} holds for $n=3$.
\end{lemma}
\begin{proof}
By compactness of $\ol{\O}\cap\ol{B_8}$ and continuity, it suffices to prove $\Theta(x) \leq  C/r$ for $x\in\O$ with $r:=|x|\geq 8$. If $\mathrm{dist}(x,\G)\geq r/4$, then $B_{r/4}(x)\subseteq\O$, and the interior estimate for the harmonic functions $\de_ju$, gives $\Theta(x) \leq  C_0/r$, since $|\de_ju| \leq  1$ by the global gradient bound. Otherwise, pick $y\in\G$ with $|x-y|<r/4$. Then $|y|>3r/4$, so $B_{r/2}(y)\subseteq\R^n\setminus\ol{B_1}$ and $u$ is stable there by \eqref{eq:soc}. Applying the curvature estimate of Proposition \ref{prop:curvbd} to $v(\xi):=(2/r)u(y+(r/2)\xi)$, which is stable in $B_1$, yields the desired bound $\Theta \leq  2C_n/r$ in $\O\cap B_{r/4}(y)\ni x$.
\end{proof}
 
\subsection{Blowdowns and the structure of $\G$ at infinity}

We will now explore the structure at infinity of a solution, satisfying \eqref{eq:soc} and the natural decay \eqref{lem:decay:eq}. For the purpose, we will study the blowdown limits of $$u_{R_k}(x):=u(R_k x)/R_k, \quad x\in \R^n, \quad \text{as }R_k\to \infty,$$ which in general are solutions of \eqref{FBP} in a weak sense, both \emph{variational} and \emph{viscosity}. To describe the first kind, we recall the notion of \emph{inner variation} of the functional $J$.

\begin{defn}[Inner variations, see Appendix A in \cite{K23nondegSL}]\label{def:vars}
Let $D\subseteq \R^n$ be a domain and let $X\in C^\infty_c(D;\R^n)$ be a smooth, compactly supported vector field. Denote by $\phi:\R\times D\to D$ its associated flow in $D$:
$$
\de_t \phi_t(x) = X(\phi_t(x)), \quad \phi_0(x) = x. 
$$
The first and second \emph{inner variations} of the functional $J(\cdot; D)$ at $v\in H^1_\text{loc}(\O)$, along the vector field $X$ are given respectively by
\begin{align*}
\d J(v;D)[X]:= \left.\frac{d}{dt}\right|_{t=0} J(v(\phi_t^{-1}(x)); D) \quad\text{and} \quad \d^2 J(v;D)[X]:= \left.\frac{d^2}{dt^2}\right|_{t=0} J(v(\phi_t^{-1}(x)); D).
\end{align*}
A nonnegative function $v:D\to [0,\infty)$ is a
\emph{variational solution} of \eqref{FBP} in $D$ if $v\in W^{1,\infty}_{\mathrm{loc}}(D)$ is harmonic in $\{v>0\}$ and
\[
\d J(v;D)[X]=\int_D \Big[\big(|\nabla v|^2+ \chrc{\{v>0\}} \big)\div X -2 \nabla v\cdot DX \nabla v\Big]\,dx=0
\qquad\text{for all }X \in C^\infty_c(D;\mathbb{R}^n).
\]
A variational solution $v$ is \emph{inner-stable} in $D$ if for all vector fields $X\in C^\infty_c(D;\R^n)$, 
$$
\d^2 J(v; D)[X] =  \int_D \Big[\big(|\nabla v|^2+ \chrc{\{v>0\}} \big)\div (\div X \, X)  + 2 [L_X\bar{\d}](dv,dv) \div X + [L_X^2 \bar{\d}](dv,dv) \Big] \,dx \geq 0,
$$
where $L_X S$ denotes the Lie derivative of a tensor field $S$ along the vector field $X= X^i \de_{x_i}$. Here, $\bar{\d} = \d^{ij}\de_{x_i}\otimes \de_{x_j}$ is the dual metric tensor and the formulas for $L_X \bar{\d}$ and $L_X^2 \bar{\d}$ calculate to (in Einstein summation convention):
\begin{align*}
(L_X \bar{\d})^{ij} &= -(\de_j X^i + \de_i X^j);\\
(L_X^2 \bar{\d})^{ij} &= -X^k \de_k (\de_j X^i + \de_i X^j) + (\de_j X^k + \de_k X^j)\de_k X^i +  (\de_i X^k + \de_k X^i)\de_k X^j. 
\end{align*}
\end{defn}

Variational solutions of \eqref{FBP} enjoy the Weiss monotonicity formula. 

\begin{prop}[Weiss monotonicity formula, \cite{Wei99}]\label{prop:WeissMono}
Let $v$ be a variational solution of \eqref{FBP} in $D$, let $x_0\in\de\{v>0\}$, and set
\[
W(v,x_0,r) := \frac{1}{r^{n}}\int_{B_r(x_0)} \big(|\nabla v|^2+\chi_{\{v>0\}}\big) dx
-\frac{1}{r^{n+1}}\int_{\de B_r(x_0)}v^2 \,d\s.
\]
Then $r\mapsto W(v,x_0,r)$ is nondecreasing on $(0,\text{dist}(x_0,\de D))$. Moreover, if $W(v,x_0,\cdot)$ is constant on $[r,R]$, then $v$ is $1$-homogeneous with respect to $x_0$
in $B_R(x_0)\setminus B_r(x_0)$, that is, $v(x)=\nabla v(x)\cdot(x-x_0)$ there. Conversely, if $v$ is $1$-homogeneous with respect to $x_0$, then
\[
W(v,x_0,r) = |\{v>0\}\cap B_r(x_0)|/r^n = \text{const} \quad \text{for all } r\in (0,\text{dist}(x_0,\de D)).
\] 
\end{prop}

We also recall the notion of a viscosity solution to \eqref{FBP}. 

\begin{defn}\label{def:visco} A nonnegative function $v\in C(D)$ is a viscosity solution of \eqref{FBP} if $v$ is harmonic in $\{v>0\}$ and 
\begin{enumerate}
\item (supersolution property) for every $x_0 \in \FB(v)$ with a tangent ball $B$ from the positive side ($x_0 \in \de B$ and $B\subset \{v>0\}$), there is $\a \leq 1$ such that 
\begin{equation}\label{def:visco:super}
v(x) = \a \langle x-x_0, e\rangle^+ + o(|x-x_0|)
\end{equation}
as $x\to x_0$ non-tangentially in $B$, with $e$ the inner normal to $\de B$ at $x_0$;
\item (subsolution property) for every $x_0 \in \FB(u)$ with a tangent ball $B$ from the zero side ($x_0 \in \de B$ and $B\subset \{v=0\}$), there is $\b \geq 1$ such that 
\begin{equation}\label{def:visco:sub}
v(x) = \b \langle x-x_0, e\rangle^+ + o(|x-x_0|)
\end{equation}
as $x\to x_0$ non-tangentially in $B^c$, with $e$ the outer normal to $\de B$ at $x_0$.
\end{enumerate}
\end{defn}
 
We will now define a class of global weak solutions $v:\R^n\to [0,\infty)$, which is particularly relevant for the argument at hand. 

\begin{defn} Let $c'=c'(n)$ be a positive constant. Denote by $\S_n=\S_n(c')$ the class of functions $v:\R^n\to [0,\infty)$ such that $0\in \FB(v)$ and $v$ is an inner-stable, variational and viscosity solution of \eqref{FBP}, which is $1$-Lipschitz and nondegenerate in the sense of
\begin{equation}\label{def:S_n:nondeg}
\sup_{B_r(x)} v \geq c' r \quad \text{for all } x\in \FB(v), r>0.
\end{equation}
\end{defn}
The class $\S_n$ enjoys nice compactness properties which we summarize in the following proposition.

\begin{prop}\label{prop:conv} Let $(v_k)_k$ be a sequence in $\S_n$ and denote $\O_k:=\{v_k>0\}$. Then a subsequence converges to a limit $v_\infty\in \S_n$, both locally uniformly and in $H^1_\text{loc}(\R^n)$. Moreover, up to relabeling indices, $\chrc{\O_k}\to \chrc{\O_\infty}$ in $L^1_\text{loc}(\R^n)$, where $\O_\infty:=\{v_\infty>0\}$, and 
\begin{equation}\label{prop:conv:haussdorff}
\ol{\O_k} \to \ol{\O_\infty}, \quad \FB(v_k) \to \FB(v_\infty) \quad \text{and} \quad \{v_k=0\} \to \{v_\infty = 0\}
\end{equation}
locally in the Hausdorff distance.
\end{prop}
\begin{proof}
The $1$-Lipschitz property of $v_k$, in combination with $0\in \FB(v_k)$, implies the uniform local boundedness of the sequence. By Arzel\`a--Ascoli, we get the locally uniform subconvergence to a $1$-Lipschitz function $v_\infty$. In particular, $v_\infty$ is harmonic in its positive phase $\O_\infty$ and satisfies the nondegeneracy bound \eqref{def:S_n:nondeg}. Since the viscosity solution property is preserved under (locally) uniform limits (\cite[Lemma 4.2]{JK16}), $v_\infty$ is a viscosity solution. 

It is well known in the literature (see \cite[Lemma 1.21]{CafSalsa}) that the convergence $v_k \to v_\infty$ holds in $H^1_\text{loc}$ and the uniform nondegeneracy implies the Hausdorff convergence \eqref{prop:conv:haussdorff} as well as the $L^1_\text{loc}$-convergence of the potentials $\chrc{\O_k}\to \chrc{\O_\infty}$ (see also Theorem 9.3 and Remark 9.4 in \cite{Kriventsov-Weiss25}). The latter and the $L^2_\text{loc}$-convergence $\n v_k\to \n v_\infty$ entail that $\d J(v_k)[X]\to \d J(v_\infty)[X]$ and $\d^2 J(v_k)[X] \to \d^2 J(v_\infty)[X]$ for every $X\in C^\infty_c(\R^n;\R^n)$, so that $v_\infty$ is an inner-stable  variational solution, as well.   We conclude that $v_\infty\in \S_n$.
\end{proof}

Blowdowns of global classical solutions converge to $1$-homogeneous weak solutions of \eqref{FBP}, which are generally referred to as ``cones". A \emph{regular cone} for the one-phase FBP in $\R^n$ is a $1$-homogeneous function $u:\R^n\to [0,\infty)$ that is a classical solution of \eqref{FBP} in $\R^n\setminus\{0\}$. We will call the cone trivial if $u=x_n^+$ is the one-space solution in suitable Euclidean coordinates. Denote by 
\begin{equation*}
n_0^*:=\sup\{n\in \N: \text{for every } 2\leq m\leq n, \text{ a regular cone in } \R^m \text{ that is stable in } \R^{m}\setminus \{0\}, \text{ is trivial}\}.
\end{equation*}
It is known that $4\leq n_0^*\leq 6$ by \cite{CJK, JS15, DSJcone} and a preprint \cite{OpenAI2026critical}, released in October 2026 by OpenAI, announced that $n_0^*=6$.

The arguments behind the next proposition, characterizing the blowdown limits of $u$, are well known among experts (cf.\ \cite[Section 4]{CFFS25} and \cite[Section 3]{FFS26}). We reproduce the ideas for the reader's benefit.

\begin{prop}\label{prop:str} Let $u$ be a global classical solution of \eqref{FBP} in $\R^n$, $2\leq n\leq n_0^*$, that satisfies \eqref{eq:soc} and has noncompact free boundary $\FB(u)$. Assume further that $u$ satisfies the natural Hessian bound
\begin{equation}\label{prop:str:Hess}
|D^2 u (x)|\leq C_0/|x| \text{ for all } |x|\geq 1.
\end{equation}
Then, in appropriate Euclidean coordinates, either $u=x_n^+$, or for every $R_k\to \infty$, there is a subsequence (up to relabeling indices) such that 
\begin{enumerate}[label=(\roman*)]
\item the blowdowns $u_k:=u_{R_k}$ converge locally uniformly and in $H^1_\text{loc}$ to $u_\infty(x):=|x_n|$;
\item $\FB(u_k)\to \FB(u_\infty)$, $\{u_k = 0\}\to \{u_\infty=0\}$ locally in the Hausdorff distance, and $\chrc{\{u_k>0\}}\to \chrc{\{u_\infty>0\}}$ in $L^1_\text{loc}$. 
\end{enumerate}
\end{prop}
\begin{proof}
By the universal Lipschitz bound, the blowdowns $u_k$ subconverge uniformly on compacts to a Lipschitz function $u_\infty$. 
Applying the Weiss monotonicity formula (Proposition \ref{prop:WeissMono}), we get that $u_\infty$ is $1$-homogeneous. 

\emph{Step 1: We claim that the blowdown limit $u_\infty\not\equiv 0$}. Suppose to the contrary that $u_k\to u_\infty\equiv 0$. Since $u_k$ are stable in $B_8\setminus B_{1/8} \subset \R^n\setminus \ol{B_{1/R_k}}$, it must be that $\FB(u_k)\cap \{1/4\leq |x|\leq 4\}=\emptyset$, for otherwise there would be a ball $B_{1/8}(p_k)\subset B_8\setminus B_{1/8}$, centered on a free boundary $p_k\in \FB(u_k)\cap \{1/4\leq |x|\leq 4\}$, over which $\sup_{B_{1/8}(p_k)} u_k \geq c$ by the nondegeneracy bound \eqref{prop:KW:nondeg}, so that $\sup_{B_8\setminus B_{1/8}} u_k\geq c$, contradicting the uniform convergence to $0$ in $B_8\setminus B_{1/8}$. Now since $\FB(u)$ is unbounded, the radius $b_k=\min\{|z|:z\in \FB(u), ~ |z|\geq 4R_k\}$ is attained at some $z_k$. The annulus $\{R_k/4 < |x| < b_k\}$ lies entirely in the positive phase $\O$ or entirely in $(\O^c)^\circ$. Consider $v_k:=u_{b_k}$ and $q_k:=z_k/b_k\in S^{n-1}$. Then $A:=\{1/16<|x|<1\}\subset b_k^{-1} \{R_k/4 < |x| < b_k\}$ lies either in the positive or in the zero phase of $v_k$, while by nondegeneracy, $\sup_{B_{1/16}(z_k/b_k)} v_k \geq c/16$. Thus, up to taking a subsequence,  $q_k\to q_\infty \in S^{n-1}$, the blowdowns $v_k$ converge to a nontrivial homogeneous function $v_\infty$ with $v_\infty(q_\infty)=0$ that either vanishes in $A$, or is positive in $A$ by the maximum principle.  In both cases, we obtain a contradiction by the homogeneity of $v_\infty$: in the first case, because $v_\infty\not\equiv 0$; in the second case -- because $v_\infty(q_\infty)=0 = v_\infty(q_\infty/2)$, so that $v_\infty$ cannot be positive in $A$.

\smallskip

\emph{Step 2: Transfer of properties to the limit.} Since the limit $u_\infty\not\equiv 0$, the Kriventsov--Weiss compactness theory of classical solutions \cite[Theorem 9.3]{Kriventsov-Weiss25} tells us that:
\begin{enumerate}[label=(\alph*)]
\item $u_\infty$ is a variational and viscosity solution in $\R^n$,  $0\in \FB(u_\infty)$, $|\n u_\infty|\leq 1$, 
\begin{equation}\label{eq:strongconv}
u_k\to u_\infty \quad \text{in } H^1_\text{loc} \quad \text{and}\quad \chrc{\{u_k>0\}}\to \chrc{\{u_\infty>0\}} \quad \text{in }L^1_\text{loc},
\end{equation}
and $\FB(u_k)\to \FB(u_\infty)$, $\{u_k = 0\}\to \{u_\infty=0\}$, locally in Hausdorff distance. 
\item $u_\infty$ is \emph{inner-stable} in $\R^n$. Since the origin has zero $H^1$-capacity, it suffices to show that $u_\infty$ is inner-stable in $\R^n\setminus \{0\}$. The latter follows from the fact that for any vector field $X\in C^\infty_c(\R^n\setminus\{0\}; \R^n)$, for all large $k$, $\text{supp } X\subset B_{1/R_k}^c$ where $u_k$ is stable and thus, inner-stable. Then the strong convergence \eqref{eq:strongconv} implies $$\d^2 J(u_\infty)[X] = \lim_{k\to\infty} \d^2 J (u_k)[X]\geq 0.$$ 
\item $u_\infty$ satisfies a nondegeneracy bound:
\begin{equation}\label{prop:str:eq:nondeg}
\sup_{B_r(x)} u_\infty \geq c'r \quad \text{for all } x\in \FB(u_\infty), r>0,
\end{equation}
for some constant $c'=c'(n)>0$. For $x\in \FB(u_\infty)\setminus\{0\}$ and every $r\leq |x|/4$,  the nondegeneracy bound \eqref{prop:KW:nondeg}, applied to $u_k$ at points $z_k\in \FB(u_k)\setminus B_{3|x|/4}$, $z_k\to x$, within the stability region $\R^n\setminus B_{1/R_k}$ of $u_k$ yields
\[
\sup_{B_r(x)} u_\infty = \lim_{k\to\infty} \sup_{B_r(z_k)} u_k \geq c_0 r. 
\]
For larger $r\in (|x|/4, 2|x|)$, $\sup_{B_r(x)} u_\infty \geq \sup_{B_{|x|/4}(x)}u_\infty \geq c_0|x|/4 \geq (c_0/4) r$. Finally, for $r\geq 2|x|$, $B_r(x)\supset B_{r/2}(0)$, so that homogeneity implies 
$$\sup_{B_r(x)} u_\infty \geq \sup_{B_{r/2}(0)} u_\infty = (r/2) \sup_{B_{1}(0)} u_\infty \geq (r/2) \sup_{B_{|z|/4}(z)} u_\infty \geq (c_0/16) r,$$ where $z\in \de B_{1/2}\cap \FB(u_\infty)$, the latter being nonempty, as $u_\infty\not\equiv 0$ is homogeneous. Thus \eqref{prop:str:eq:nondeg} holds with $c':=c_0/16$.
\end{enumerate}

\smallskip

\emph{Step 3:  We claim that either $u_\infty = x_n^+$ or $u_\infty = |x_n|$ in appropriate Euclidean coordinates.}  By the first two steps, we have deduced that $u_\infty$ is $1$-homogeneous and belongs to the class $\S_n$.  Proposition \ref{prop:conv} tells us that $\S_n$ is closed under taking blow-up limits of any given member $v\in \S_n$. That is, if  $v_k(x):=v(y+r_k x)/r_k$, $r_k\to 0$, is a blow-up sequence at some point $y\in \FB(v)$, then $v_k$ subconverges locally uniformly to $v_\infty\in \S_n$. Furthermore, $v_\infty$ is also homogeneous of degree $1$ by the Weiss monotonicity formula, with $W(v_\infty, 0, 1)=\lim_{k\to \infty} W(v_k, 0, 1) = \lim_{k\to \infty} W(v, y, r_k)$. 

Let us first prove more generally that if $v\in \S_n$ is $1$-homogeneous and $2\leq n\leq n_0^*$, then $v$ is either  a half-space solution or a wedge solution $v(x)=a|x_n|$ for some $a\in (0,1]$, in suitable Euclidean coordinates. We argue by induction on $n\leq n_0^*$. For the base case $n=2$, it is not hard to check that any homogeneous variational solution $v\in \S_n$ has to be of the form $v=x_2^+$  or $v=a|x_2|$ where $a>0$ by nondegeneracy and $a\leq 1$ by the Lipschitz bound. 

Now assume that the statement above is true up to dimension $(n-1)$ and consider a homogeneous $v\in \S_n$. Let $y\in \FB(v)\cap \de B_1$ be any point on the spherical link and choose Euclidean coordinates so that $y=e_1$. Consider a blow-up sequence $v_k(x)=v(e_1+r_k x)/r_k$, $r_k\to 0^+$. By the discussion above, up to taking a subsequence, $v_k\to v_\infty$ in $\S_n$, with $v_\infty$ $1$-homogeneous. Furthermore, by homogeneity of $v$,
$$v_\infty(x+t e_1)= \lim_k \frac{1}{r_k} v(e_1 (1+tr_k) +r_k x) =\lim_k  \frac{1+tr_k}{r_k} v\left(e_1 +\frac{r_k}{1+tr_k} x\right) = v_\infty(x) \quad \text{ for all } t\in \R,
$$ so that $v_\infty$ is constant in the $e_1$-direction. Define $\bar{v}_\infty(x'):=v_{\infty}(0,x')$ for $x'\in \R^{n-1}$; it's not hard to see that the homogeneous $\bar{v}_\infty$ belongs to $\S_{n-1}$ (the Lipschitz, variational, viscosity, nondegeneracy and inner stability properties descend). Therefore, by the inductive assumption, $\bar{v}_\infty$ is either a half-space solution or a wedge in $\R^{n-1}$, so that $v_\infty$ is a half-space or a wedge. In the first scenario, $\FB(v)$ must be locally flat near $y$ by the Hausdorff convergence, so that by the ``flat $\Rightarrow$ smooth" principle for viscosity solutions  (\cite{AC81,DS2011}), $\FB(v)$ is smooth at $y$ (separating positive from zero phase). In the second scenario, $|B_1| = W(v_\infty,0,1)=\lim_{k\to \infty} W(v, y, r_k)$ and since $W(v,y, r)$ is increasing in $r$, and $$\lim_{r\to\infty} W(v,y, r) = W(v,0,1) = |\{v>0\}\cap B_1|\leq |B_1|$$ by the homogeneity of $v$, it must be that $W(v,y,r)=|B_1|$ is constant in $r>0$. This entails that $v(y+x)$ is $1$-homogeneous in $x$, so that $v(y+x) = v_\infty(x)$ is a wedge, meaning that $v$ is itself a wedge solution. To summarize, we have obtained that either $v$ is a wedge, or $\FB(v)$ is smooth at every $y\in \FB(v)\cap \de B_1$, i.e.\ $v$ is a regular cone. Since inner stability for regular cones implies stability in $\R^n\setminus \{0\}$ (by \cite[Proposition B.3]{K23nondegSL}, $Q(\phi) = \frac{1}{2}\d^2 J(v)[X]$ for $X = \phi \n v/|\n v|^2$ in $\{v>0\}$ and $\n v\neq 0$ for cones), the fact that $n\leq n_0^*$ means that $v$ must be a half-space solution, so that we conclude the inductive step.

Applying this to $u_\infty$, we deduce that either $u_\infty = x_n^+$ or $u_\infty = a|x_n|$ with $a\in (0,1]$, so it only remains to show that the constant $a=1$ in the wedge scenario. Fix $\d>0$, pick $x\in \{x\in \ol{B_2}\setminus B_{1}:u_k(x)>0\}$ with $d(x,\FB(u_k)) \leq \d \leq 1/4$ and let $z\in \FB(u_k)$ be its nearest point. The open segment from $z$ to $x$, $\{(1-t)z+tx: t\in (0,1)\}$ lies in $\{x: u_k(x)>0, |x|\geq 1/4\}$, where $|D^2 u_k| \leq 4 C_0$ by the Hessian bound \eqref{prop:str:Hess}. As $|\n u_k(z)|=1$, we get that 
\begin{equation}\label{prop:str:eq:slope}
||\n u_k(x)| - 1| \leq 4 C_0 \d \quad \text{for all } x\in  \{x\in \ol{B_2}\setminus B_{1}: u_k(x)>0, d(x,\FB(u_k))\leq \d \}.
\end{equation}
By the local Hausdorff convergence of $\FB(u_k)$ to $\{x_n=0\}$, we have that $S:=\{|x_n|<\d/2\}\cap [\ol{B_2}\setminus B_{1}]$ is contained in a $\d$-neighbourhood of $\FB(u_k)$ for all large $k$. As $\n u_k\to \n u_\infty$ in $L^2(S)$, up to taking a subsequence, we have $|\n u_k| \to |\n u_\infty|=a$ a.e.\ on $S$. Since $|\{x\in S: u_k(x)=0\}|\to 0$ as $k\to \infty$ (on account of the $L^1_\text{loc}$ convergence of $\chrc{\{u_k>0\}} \to \chrc{\{u_\infty>0\}} =1$), \eqref{prop:str:eq:slope} implies that $|a-1|\leq 4 C_0 \d$. As $\d>0$ is arbitrary, we deduce that $a=1$. 

\smallskip

\emph{Step 4: Conclusion}. If $u_\infty= x_n^+$, then by the strong convergence \eqref{eq:strongconv}
\[
|B_1|/2 = W(u_\infty, 0, 1) = \lim_{k\to\infty} W(u_k, 0, 1) = W(u, 0, R_k),
\]
while, at the same time, $\lim_{r\to 0} W(u,0, r) =|B_1|/2$ since $0\in \FB(u)$ and $u$ is a classical solution. By Proposition \ref{prop:WeissMono}, one deduces that $W(u,0, r) \equiv |B_1|/2$ is constant in $r$, whence $u$ itself is $1$-homogeneous and $u=u_\infty=x_n^+$. Otherwise, $u_\infty(x)=|x_n|$ and the stated convergence in (i) and (ii) were established in Step 2(a).
\end{proof}

As a corollary, we obtain the structure at infinity.
\begin{coro}\label{coro:str} Assume that we are in the setting of Proposition \ref{prop:str}. If $u$ is not a half-space solution, then for every $\e>0$, there exists $R>0$ with the following property. For every $r\geq R$, there is an appropriate Euclidean system $(x',x_n)$ on $\R^{n-1}\times \R$  and  two functions $h_-<h_+$, smooth on $D:=\{x'\in \R^{n-1}: 1/4<|x'|<4\}$ with $\|h_\pm \|_{C^{1}(D)}\leq \e$, such that 
\[
\{u_r=0\}\cap (B_2\setminus \ol{B_{1/2}}) = \left\{(x', x_n) \in (B_2\setminus \ol{B_{1/2}}): h_-(x')\leq x_n\leq h_+(x')\right\}.
\]
Moreover, $\|D^2 h_\pm\|_{L^\infty(D)}\leq C$, for some $C=C(C_0)$. 
\end{coro}
\begin{proof}
Suppose that the statement fails for some $\e>0$ along a sequence $R_k\to \infty$ for every choice of Euclidean coordinates. Then, after passing to a subsequence, in some Euclidean coordinates, $u_k:=u_{R_k}\to |x_n|$ locally uniformly and there are $\d_k\to 0$ with
\begin{equation}\label{coro:str:eq}
\FB(u_k)\cap B_8 \subset \{|x_n|<\d_k\}, \qquad B_8\cap \{|x_n|\geq \d_k\} \subset \{u_k>0\}, \qquad \sup_{B_8} |u_k-|x_n||\leq \d_k.
\end{equation}
Let $A:= B_6\setminus \ol{B_{1/6}}$. The Hessian bound \eqref{prop:str:Hess} implies that for $k$ large,
\begin{equation}
|D^2 u_k|\leq C_1:=6C_0 \quad \text{on } \ol{\{u_k>0\}}\cap A. 
\end{equation}
Denote by $Q$ the cylinder 
$$
Q:=\{(x',x_n): x' \in D, |x_n|<1/8\}\subset A,
$$ 
so that for large $k$, we have by the Hausdorff convergence, $\{u_k=0\} \cap B_2\setminus B_{1/2}\subset Q$. Set 
\[
\Sigma_k:=  \FB(u_k)\cap Q. 
\]

We claim that the outer unit normal $\nu=-\n u$ to $\Sigma_k$ is almost vertical for large $k$, i.e.  for every $\eta>0$,
\begin{equation}\label{coro:str:vert}
|\nu \cdot e_n| \geq 1 - \eta \quad \text{on } \Sigma_k,
\end{equation}
whenever $k$ is large enough. Indeed, for fixed large $k$, let $z\in \FB(u_k)\cap Q$ and set $f(t):=u_k(z-t \nu(z))$. We see that $f(0)=0$, $f'(0)=1$ and $f''(t)\leq C_1$ as long as $z - t \nu(z) \in \{u_k>0\}\cap A$. Thus for $t\in (0,c)$ up to unit size, where $c:=\min(1/16, 1/C_1)$, $f(t)\geq t - C_1 t^2/2 >0$, so that the segment $\{z-t\nu(z): t\in (0, c)\}\subset \{u_k>0\}\cap A$. But then \eqref{coro:str:eq} implies
\[
t - C_1 t^2/2 \leq u_k(z + t \n u_k(z)) \leq |z_n+ t \de_n u_k(z)| + \d_k \leq t  |\nu(z) \cdot e_n| + 2\d_k, 
\]
which, in turn, yields $|\nu(z) \cdot e_n|\geq 1- C_1 t/2 - 2\d_k/t$. Given $\eta>0$, find $t=\tau\in (0,c)$ such that $C_1 t \leq \eta$ and then $k$ large, so that $2\d_k/\tau \leq \eta /2$, so that one obtains the desired bound \eqref{coro:str:vert}. 

Let $\pi: Q\to D$ denote the projection $(x',x_n)\mapsto x'$. The bound in \eqref{coro:str:vert} implies that $\pi|_{\Sigma_k}:\Sigma_k \to D$  is a local diffeomorphism. On the other hand, $\pi_{\Sigma_k}$ is proper since for every compact $K\subset D$, $\pi|_{\Sigma_k}^{-1}(K) = K\times [-1/8,1/8] \cap \FB(u_k)$ is compact. Hence, it is a covering map, so the cardinality $N(x')$ of each fiber $\pi^{-1}(x')\cap \Sigma_k$ is constant on each connected component of $D$ (in $n=2$, $D$ consists of two disjoint intervals; in $n\geq 3$, $D$ is connected). Since $\Sigma_k\to D\times \{0\}$ in the Hausdorff distance, we see that $N(x')\geq 1$. 

We will show that $N(x')=2$ for every $x'\in D$. Let $x'\in D$. By \eqref{coro:str}, the two endpoints of every vertical segment $\pi^{-1}(x')$ lie in the positive phase of $u_k$, meaning that $N(x')$ is even, so that $N=N(x')\geq 2$. Suppose that $N(x')\geq 4$ and let $t_1<\cdots <t_N$ denote the heights of the intersection points of the segment $\pi^{-1}(x')$ with $\Sigma_k$. Then $I:=(t_2, t_3)$ is a positive-phase interval with $|I|\leq 2\d_k$. Denoting $g(t):=u_k(x',t)$ for $t\in [t_2,t_3]$, we have $|g''|\leq C_1$, while $g'(t_2)=\n u_k (x',t_2)\cdot e_n\geq 1-\eta$. Integrating, we obtain for $t\in \ol{I}$
\[
g(t)\geq (1-\eta) (t-t_2) - \frac{C_1}{2}(t-t_2)^2 \quad \text{for } t\in \ol{I},
\]
so that $g(t_3)\geq (1-\eta)|I|/2>0$ when $|I|\leq 2\d_k$ is sufficiently small, which is a contradiction. We deduce that $N(x')=2$ for every $x'\in D$.

Therefore, $\pi|_{\Sigma_k}$ is a two-sheeted covering of $D$ and let $h_-(x')<h_+(x')$ be the two heights over $x'$. Then $h_\pm$ are smooth on $D$, $\Sigma_k$ consists of the two disjoint graphs $\{(x',h_\pm(x'):x'\in D\}$ and 
$$
\{x\in Q: u_k(x)=0\} = \{x\in Q: h_-(x')\leq x_n \leq h_+(x')\}.
$$
Moreover, $\|h_\pm\|_{L^\infty(D)}\leq \d_k$ and, by \eqref{coro:str:vert}, $\|\n h_\pm\|_{L^\infty(D)} = \sqrt{1 - |\nu \cdot e_n|^2}/|\nu \cdot e_n|\leq \frac{\sqrt{2\eta}}{1-\eta}$, so that
\[
\|h_\pm\|_{C^1(D)} \leq \d_k + \frac{\sqrt{2\eta}}{1-\eta} \leq \e.
\]
This contradicts the initial choice of the blowdown sequence. 

Finally, we note that as $|Dh_\pm|\leq 1$, $|D^2 h_\pm|\leq C |A_{\Sigma}|$, where $A_{\Sigma}$ is the second fundamental form of $\Sigma_k$. Since $A_{\Sigma}$ is the restriction of the Hessian $D^2 u$ to the tangent plane to $\Sigma$ (on account of $|\n u|=1$ on $\Sigma$), we conclude that $|D^2 h_\pm| \leq C |D^2 u|\leq C C_1$. 
\end{proof}

\begin{coro}[Finite topology]\label{coro:topology}
Assume that we are in the setting of  Proposition \ref{prop:str} and that $u$ is not a half-space solution. Then there are $R_0\geq 2$ and $\bar{C}_0<\infty$ such that:
\begin{enumerate}[label=(\alph*)]
\item For every $r\geq R_0$, $\G\cap\ol{B_r}$ is a compact smooth surface with boundary $\G\cap\de B_r$, diffeomorphic to $\G\cap\ol{B_{R_0}}$. Moreover, $\G\setminus B_{R_0}$ is diffeomorphic to $(\G\cap\de B_{R_0})\times[R_0,\infty)$. 

\item Let $n=3$. For every $r\geq R_0$, $\G\cap\de B_r$ is the union of two smooth closed curves $\g_+$ and $\g_-$, and the total curvature of these, as space curves, satisfies $\int_{\G\cap\de B_r}|\k_{\g}|\,ds\leq \bar{C}_0$.
\end{enumerate}
\end{coro}

\begin{proof}
(a) Let $R_0$ be the radius from Corollary \ref{coro:str}, corresponding to an $\e \leq 1/2$ to be chosen sufficiently small.  Take any $z\in \G=\FB(u)$ with $r:=|z|\geq R_0$. Denote $\G_r:=r^{-1}\G$. After rescaling by $r$, there are Euclidean coordinates, such that $\G_r\cap B_{2}\setminus \ol{B_{1/2}}$ is locally represented as a bigraph $(x',h_\pm(x'))$ with $\|h_\pm\|_{C^1}\leq 1/2$. Without loss of generality, the rescaled point $x:=z/r = (x', h_+(x'))\in \de B_1\cap \G_r$ lies on the upper leaf. We see that
\[
|(z/|z|)\cdot \nu(z)| = |x\cdot \nu_{\G_r}(x)| = \left|\frac{(x', h_+(x'))\cdot (\n h_+(x'), -1)}{\sqrt{1+|\n h_+(x')|^2}}\right| \leq |\n h_+(x')| + |h_+(x')| \leq \|h_+\|_{C^1} \leq \e. 
\]
As a result, $|\n_\G |z||^2 = 1 - |(z/|z|)\cdot \nu_\G(z)|^2 \geq 1-\e^2\geq 3/4$ for all $z\in \G\cap B_{R_0}^c$, so that any $r\geq R_0$ is  a regular value of $f(z):=|z|$ on $\G$. Therefore, $\G\cap\ol{B_r}$ is a compact surface with boundary $\G\cap\de B_r$. Moreover, as $f$ is proper on $\G$ and has no critical points on $\G\cap B_{R_0}^c$, \cite[Theorem 3.1]{Mil63} implies that $\G\cap \ol{B_r}=\{z\in \G: f(z) \leq r\}$ is diffeomorphic to $\G\cap \ol{B_{R_0}}=\{z\in \G: f(z) \leq R_0\}$ for all $r\geq R_0$, and that $\G\setminus B_{R_0}$ is diffeomorphic to $(\G\cap \de B_{R_0})\times [R_0, \infty)$, with diffeomorphisms generated by the flow of the vector field $\n_\G f/ |\n_\G f|^2$. 

\medskip
 
(b) For $r\geq R_0$, in $n=3$ dimensions, the intersection $\G_r\cap\de B_1$ consists of two smooth curves:
$$\{(x',h_j(x'):\ |x'|^2+h_j(x')^2=1\}, \qquad j=\pm, $$
the intersections of $\de B_1$ with the two graphs $x_n=h_\pm (x')$ composing $\G_r\cap B_2\setminus \ol{B_{1/2}}$. In polar coordinates $x'=t\o(\th)$, $\o(\th)=(\cos\th,\sin\th)$, the equation reads $\Phi(t,\th):=t^2+h_j(t\o(\th))^2-1=0$, and $\de_t\Phi \geq 2t-2 \e^2\geq \frac{1}{2}$ for $t\in(\frac{1}{2},2)$. By the implicit function theorem there is a unique solution 
$$t=t_j(\th)\in[(1-\e^2)^{1/2},1], \quad j=\pm$$ 
and $t_j$ is $C^2$ with $\|t_j-1\|_{C^1(S^1)}\leq C\e$, for an absolute constant $C$. Hence the curve is a single closed curve $$\g_j(\th):=(t_j(\th)\o(\th),h_j(t_j(\th)\o(\th))), \quad \th\in S^1, \quad j=\pm, $$ with $\|\g_j-(\o,0)\|_{C^1(S^1)}\leq C \e$. Thus, for $\e$ small, we have $|\dot\g_j| = |\de \g_j/\de\theta |\geq 1 - C\e \geq 1/2$ and the length $L(\g_j)$ of the curve $\g_j$, $j=\pm$, is bounded by
$L(\g_j)=\int_{0}^{2\pi} |\dot\g_j|\, d\theta \leq \int_{0}^{2\pi} (1+ C\e)\, d\theta \leq 3\pi.$ Moreover, as  $\|h_\pm\|_{C^2(B_{2}\setminus \ol{B_{1/2}})}\leq C$, the chain rule implies that $\|\g_j\|_{C^2(S^1)}\leq C_1$, so that the curvature of $\g_j$, $$|\k_{\g_j}|=|\dot\g_j\times\ddot\g_j|/|\dot\g_j|^3\leq \frac{C_1}{(1/2)^2} =:C_2.$$
Since the total curvature  is invariant under dilations, we conclude that for every $r\geq R_0$,
$$\int_{\de B_r \cap \G}|\k_\g|\,ds = \sum_{j\in \pm}\int_{\g_j} |\k_{\g_j}| \, ds \leq C_2(L(\g_+) + L(\g_-)) \leq 6\pi C_2=:\bar{C}_0.
$$
\end{proof}

Using the structure at infinity we have just established, we will apply the Jerison--Savin inequality in $\R^3$ to bound the total mean curvature of a solution that has finite Morse index. 

\subsection{The Jerison-Savin inequality and the proof of Theorem \ref{thm:3D}}
We lay out the computations of \cite[Section 2]{JS15} in the setting of a general classical solution to \eqref{FBP}. 
 
\begin{lemma}[Boundary identities]\label{lem:bdryid}
At every point of $\G$,
\begin{equation}\label{eq:D2uonG}
D^2 u(\t,\nu)=0\ \text{ for } \t\in T\G,\qquad D^2 u(\nu,\nu)=-H=-\textstyle\sum_i\k_i,\qquad \Theta^2=\sum_i\k_i^2+H^2,
\end{equation}
and
\begin{equation}\label{eq:dnuTheta}
\frac{1}{2}\de_\nu(\Theta^2)=\sum_i\k_i(H+\k_i)^2.
\end{equation}
In particular, for $n=3$,
\begin{equation}\label{eq:Simonsbdry}
H\Theta^2-\tfrac{1}{4}\de_\nu(\Theta^2)=\tfrac{3}{2}\,H K_\G \qquad\text{and}\qquad H K_\G\geq \tfrac{1}{\sqrt2}\,K_\G\,\Theta.
\end{equation}
\end{lemma}
\begin{proof}
Fix $p\in\G$, translate $p$ to $0$ and rotate so that $\n u(0)=e_n$, i.e.\ $\nu(0)=-e_n$. Near $0$, $\O = \{x_n>g(x')\}$ with $g(0)=0$, $\n g(0)=0$ and $D^2g(0)$ diagonal. Differentiating $u(x',g(x'))=0$ twice at $0$ gives $u_{ij}(0)=-g_{ij}(0)=:\k_i\d_{ij}$ for $i,j<n$. Let $F:=|\n u|^2$, so that $F(x',g(x'))=1$. Differentiating once at $0$ gives $F_i(0)=2u_{in}(0)=0$ for $i<n$; hence $D^2u(\t,\nu)=0$, and harmonicity gives $u_{nn}(0) = -\sum_i\k_i$. Since $u_{nn}=D^2u(\nu,\nu)$ and $H = -u_{\nu\nu} = \sum_{i} \k_i$, we obtain \eqref{eq:D2uonG}.

Differentiating $F=1$ twice at $0$ gives, for $i<n$, $F_{ii}(0) = -F_n(0)g_{ii}(0)=F_n(0)\k_i$, where $F_n(0)=2u_{nn}(0)=-2H$. On the other hand $F_{ii}(0) =2\sum_ku_{ki}^2+2u_{nii}=2(\k_i^2+u_{iin})(0)$. Hence $u_{iin}(0)=-\k_i(H+\k_i)$ for $i<n$, and, using $u_{nnn}=-\sum_{i<n}u_{iin}$,
\[
\frac{1}{2}\de_\nu(\Theta^2)(0)=-\sum_{a,b}u_{ab}u_{abn}=-\sum_{i<n}\k_iu_{iin}+Hu_{nnn}=-\sum_{i<n}(\k_i+H)u_{iin}=\sum_i\k_i(H+\k_i)^2.
\]
For $n=3$, writing $H=\k_1+\k_2$, a direct expansion gives $$H(\k_1^2+\k_2^2+H^2)-\frac12\big(\k_1(H+\k_1)^2+\k_2(H+\k_2)^2\big)=\frac{3}{2} H\k_1\k_2,$$ which is the first identity in \eqref{eq:Simonsbdry}. For the inequality, note that $2H^2-\Theta^2=2 K_\G$ by \eqref{eq:D2uonG}. If $K_\G\geq 0$, then $\Theta \leq \sqrt{2}H$ (recall $H\geq 0$), so $H K_\G\geq K_\G\Theta/\sqrt2$. If $K_\G<0$, then $\Theta>\sqrt2H$ and again $HK_\G\geq K_\G\Theta/\sqrt2$.
\end{proof}
 
\begin{lemma}[Interior inequality]\label{lem:Kato}
Let $A$ be a symmetric $n\times n$ matrix and $T$ a fully symmetric $3$-tensor on $\R^n$ with $\sum_iT_{iik}=0$ for all $k$. Then $\sum_k\big(\sum_{ij}A_{ij}T_{ijk}\big)^2 \leq \frac{n}{n+2}|A|^2|T|^2$. In particular, if $u$ is harmonic, then $\big|\n|D^2 u|^2\big|^2 \leq \frac{4n}{n+2}|D^2 u|^2|D^3u|^2$.
\end{lemma}
\begin{proof}
Diagonalize $A=\mathrm{diag}(a_1,\ldots,a_n)$. By Cauchy--Schwarz, $(\sum_i a_i T_{iik})^2 \leq |A|^2\sum_i T_{iik}^2$, so it suffices to show $\sum_{i,k}T_{iik}^2 \leq \frac{n}{n+2}|T|^2$. Fix $k$ and let $X_k:=\sum_{i\neq k} T_{iik}^2$, $Y_k:=T_{kkk}^2$. Since $T_{kkk} = -\sum_{i\neq k}T_{iik}$, we have $Y_k \leq (n-1)X_k$. Each entry $T_{iik}$, $i\neq k$, occurs three times in $|T|^2$ (as $T_{iik},T_{iki},T_{kii}$), so $|T|^2\geq \sum_k(Y_k+3X_k)\geq\frac{n+2}{n}\sum_k (Y_k+X_k)=\frac{n+2}{n}\sum_{i,k}T_{iik}^2$. The last claim follows with $A=D^2u$, $T=D^3u$, which is fully symmetric and trace-free in each pair of indices because $\D u=0$.
\end{proof}

\begin{prop}[Jerison-Savin type inequality]\label{prop:JS} Let $u:\R^3 \to [0,\infty)$ be a global classical solution to \eqref{FBP} that is stable in $\R^n\setminus \ol{B_1}$. For every $\f\in C^1_c(\R^3\setminus\ol{B_1})$, we have
\[
\int_\G H^2\f^2 \, d\s+\frac{1}{12} \int_{\O} \frac{|\n\Theta|^2}{\Theta}\f^2 \, dx  \leq  9\int_\O \Theta |\n\f|^2\,dx -\frac{21}{2\sqrt{2}}\int_\G K_\G \f^2\, d\s,
\]
where the integrand of the second term is understood to be $0$ on $\{\Theta=0\}$.
\end{prop}
\begin{proof}
For $\d>0$ let $\Theta_\d:=(\Theta^2+\d^2)^{1/2}$ be a regularization of the Hessian $\Theta = |D^2 u|$ and let $f:=\Theta_\d^{1/2}$. Both $\Theta_\d$ and $f$ are smooth and positive on $\ol{\O}$. Since $f\f\in C^1_c(\ol{\O}\cap(\R^3\setminus\ol{B_1}))$, stability and integration by parts yield
\begin{equation}\label{eq:Simons1}
\int_\G H\Theta_\d \f^2\,d\s \leq \int_\O|\n(f \f)|^2=\int_\O\Theta_\d |\n\f|^2-\int_\O f\D f\,\f^2+\int_\G f\de_\nu f \f^2\,d\s.
\end{equation}
Combining $\frac{1}{2}\D(\Theta_\d^2) = |D^3u|^2$ and Lemma \ref{lem:Kato}, which gives $|\n\Theta_\d|^2 = \frac{|\n \Theta^2|^2}{4 \Theta_\d^2} \leq \frac{3}{5}|D^3 u|^2$, we get
\[
f\D f=\frac{2|D^3u|^2 - 3|\n\Theta_\d|^2}{4\Theta_\d}\geq \frac{|\n\Theta_\d|^2}{12 \Theta_\d}=\frac{1}{3}|\n f|^2\geq 0.
\]
On $\G$, $f\de_\nu f=\frac{1}{4}\de_\nu(\Theta^2)/\Theta_\d$, so by \eqref{eq:Simonsbdry} and $H\geq0$,
\[
B_\d:=H\Theta_\d - f\de_\nu f=\frac{H\Theta^2-\frac{1}{4}\de_\nu(\Theta^2) + H\d^2}{\Theta_\d}\geq\frac{3}{2}\,\frac{H K_\G}{\Theta_\d}.
\]
Thus \eqref{eq:Simons1} gives $\int_\O f\D f\,\f^2  \leq  \int_\O\Theta_\d|\n\f|^2 - \int_\G B_\d\f^2$. Using the first inequality in \eqref{eq:Simons1} once more, now with $|\n(f \f)|^2 \leq  2\Theta_\d|\n\f|^2+2|\n f|^2 \f^2$, and then $|\n f|^2 \leq  3f\D f$,
\begin{align}
\int_\G H\Theta_\d\f^2+\frac{1}{3}\int_\O|\n f|^2 \f^2 & \leq 2\int_\O\Theta_\d |\n\f|^2 + \left(2+ \frac{1}{3}\right) \int_\O|\n f|^2 \f^2 \leq  2\int_\O\Theta_\d |\n\f|^2 +7\int_\O f\D f\,\f^2 \notag \\
& \leq  9\int_\O\Theta_\d|\n\f|^2-\frac{21}{2}\int_\G\frac{HK_\G}{\Theta_\d}\f^2. \label{eq:Simons2}
\end{align}
Let $\d\downarrow 0$ in \eqref{eq:Simons2}. On the left, $H\Theta_\d\geq H\Theta\geq H^2$ and 
\[
\frac{1}{3}|\n f|^2=\frac{|\n\Theta_\d|^2}{12 \Theta_\d}=\frac{\Theta^2|\n\Theta|^2}{12 \Theta_\d^3}\ \uparrow\ \frac{|\n\Theta|^2}{12 \Theta} \quad \text{on } \{\Theta>0\},
\]
so monotone convergence applies. On the right, $|HK_\G/\Theta_\d| \leq |K_\G|$ and $HK_\G/\Theta_\d\to HK_\G/\Theta$ (which is $0$ where $\Theta=0$, since there $H=K_\G=0$). Using dominated convergence and \eqref{eq:Simonsbdry}, we conclude the proof.
\end{proof}

By Proposition \ref{prop:JS}, Theorem \ref{thm:3D} reduces to a lower bound for $\int_\G K_\G\f^2$, which we derive from the Gauss--Bonnet theorem.

\begin{proof}[The proof of Theorem \ref{thm:3D}]
If $u$ has compact free boundary, then a classical argument with the Kelvin transform and B\^ocher's theorem yields that $u(x)= b+ O(1/|x|)$ for some $b>0$, as $|x|\to \infty$, so that  $w(x):=b-u(x)\to 0$ and interior estimates give $\n w(x)\to 0$  as $|x|\to\infty$. Moreover, by the maximum principle $w>0$ in $\O$. Applying Sirakov's exterior domain Serrin-type theorem (\cite{sirakov2001symmetry}) to $w$, one concludes that $\O$  is the complement of a ball and $w$, and thus $u(x)=U(|x|)$, is radially symmetric. By recentering and rescaling, we may assume that $\O=\{|x|>1\}$ and solving the radial initial value problem for $U$, one obtains $U=(1-|x|^{-1})^+$ and confirms that $u$ is the ball complement solution.

Now assume $u$  has non-compact free boundary $\FB(u)$, satisfies \eqref{eq:soc} and is not a half-space solution. Let $R_0\geq 2$, $\bar{C}_0$ be as in Corollary \ref{coro:topology}. By Corollary \ref{coro:topology}(a), the Euler characteristic $\chi_0:=\chi(\G\cap\ol{B_r})$ does not depend on $r$ for $r\geq R_0$. Therefore, for these large $r$, the Gauss--Bonnet theorem, applied to each component of the compact surface $\G\cap\ol{B_r}$, gives $\int_{\G\cap B_r}K_\G\,d\s+\int_{\G\cap\de B_r}k_g\,ds=2\pi\chi_0$, where $k_g$ is the geodesic curvature of $\G\cap\de B_r$ in $\G$. Since $|k_g|\leq|\k_\g|$, Corollary \ref{coro:topology}(b) yields
\begin{equation}\label{eq:GB}
\int_{\G\cap B_r} K_\G \,d\s \geq 2\pi \chi_0 - \bar{C}_0 \qquad\text{for all }r\geq R_0.
\end{equation}
 
Let $\eta\in C^\infty_c([0,\infty))$ be a standard cut-off function, such that $\eta =1$ on $[0,1]$, $\eta = 0$ on $[2,\infty)$ and $|\eta'| \leq 2$. Denote $\eta_s(t):=\eta(t/s)$. Set $\f_r:=\eta_r(1-\eta_{R_0})\in C^1_c(\R^3\setminus\ol{B_1})$. By \eqref{eq:D2uonG}, $$|K_\G|\leq\frac{1}{2}(\k_1^2+\k_2^2)\leq\frac{1}{2}\Theta^2,$$ so we get by Lemma \ref{lem:decay} and the area bound \eqref{eq:area} that
\[
\int_{\G\cap(B_{2r}\setminus B_r)} |K_\G|\, d\s\leq\frac{C_0^2}{2r^2} \s(\G\cap B_{2r}) \leq C_1.
\]
Since $\f_r^2=\eta_r^2-\eta_r^2\big(1-(1-\eta_{R_0})^2\big)$ and $0\leq \eta_r^2(1-(1-\eta_{R_0})^2) \leq 1$ is supported in $B_{2R_0}$, \eqref{eq:GB} gives
\begin{align}
\int_\G K_\G\f_r^2\,d\s & \geq \int_{\G\cap B_r} K_\G \eta_r^2 - \int_{\G\cap B_{2R_0}} |K_\G| \geq \int_{\G\cap B_r} K_\G - \int_{\G\cap(B_{2r}\setminus B_r)}|K_\G|   - \int_{\G\cap B_{2R_0}} |K_\G| \notag \\
& \geq 2\pi \chi_0 -\bar{C}_0 - C_1 - \int_{\G\cap B_{2R_0}}|K_\G| \geq -C_2. \label{proofT3:C2}
\end{align}
On the other hand, by Lemma \ref{lem:decay},
\begin{equation}\label{proofT3:C3}
\int_\O\Theta|\n\f_r|^2\,dx \leq 2 \int_{B_{2r}\setminus B_r}\frac{C_0}{r}\cdot\frac{4}{r^2}\,dx + 2\int_{\O\cap B_{2R_0}}\Theta|\n\eta_{R_0}|^2\,dx\leq C_3. 
\end{equation}
On account of \eqref{proofT3:C2} and \eqref{proofT3:C3}, Proposition \ref{prop:JS} now gives 
$$\int_{\G\cap(B_r\setminus B_{2R_0})} H^2\,d\s \leq \int_\G H^2 \f_r^2\,d\s\leq C$$ for all $r\geq2R_0$, with $C$ independent of $r$. Since $\G\cap\ol{B_{2R_0}}$ is compact, we conclude that $\int_\G H^2\,d\s<\infty$. The topological statements are contained in Corollary \ref{coro:topology}.
\end{proof}

\begin{proof}[Proof of Corollary \ref{coro:main}]
(i) $\Leftrightarrow$ (ii) is Theorem \ref{thm:stableoutside}, (ii) $\Rightarrow$ (iii) is Theorem \ref{thm:3D}, and (iii) $\Rightarrow$ (i), together with the bound on $\ind(u)$, is Theorem \ref{thm:main} with $n=3$.
\end{proof}

\appendix
 
\section{Sobolev and trace inequalities on one-phase domains}\label{app:Sobolev}
In this appendix, $u$ is a classical solution of \eqref{FBP} in a domain $D\subseteq\R^n$, $n\geq2$, with
\begin{equation}\label{eq:Lip}
|\n u| \leq  L \quad \text{in } \O=\{u>0\}\subseteq D,
\end{equation}
and test functions belong to $C^1_c(\ol{\O}\cap D)$. Note that $L \geq 1$ if $\FB(u)\neq\emptyset$, since $|\n u|=1$ on $\FB(u)$. For global solutions, \eqref{eq:Lip} holds with $L=1$ by \cite[Proposition A.5]{KW24}.  

We record first the following Sobolev trace inequality on $\O$. Denote by $H^1_\G(\O)$ the completion of $C^1_c(\ol{\O}\cap D)$ with respect to the $H^1(\O)$-norm. 
 
\begin{prop}[{\cite[Proposition A.1]{BK24}}]\label{prop:trace:L1}
For every $\psi\in C^1_c(\ol{\O}\cap D)$,
\begin{equation}\label{prop:trace:L1:eq}
\int_{\FB(u)}\psi\,d\s=-\int_\O\n\psi\cdot\n u\,dx \leq  L\int_\O|\n\psi|\,dx .
\end{equation}
Moreover, $\int_{\FB(u)}|\psi|\,d\s \leq  L\int_\O|\n\psi|\,dx$ and 
\begin{equation}\label{prop:trace:L2:eq}
\|\Tr \f\|^2_{L^2(\FB(u))}\leq 2L \|D\f\|_{L^2(\O)} \|\f\|_{L^2(\O)} \quad \text{for all } \f \in H^1_\G(\O).
\end{equation}
\end{prop}
\begin{proof}
The vector field $X:=\psi\n u$ belongs to $C^1(\ol{\O})$, has compact support in $D$, and $\div X=\n\psi\cdot\n u$ since $\D u=0$. On $\FB(u)$ we have $X\cdot\nu=\psi \de_\nu u=-\psi$. The divergence theorem on the smooth (near $\supp\psi$) open set $\O$ gives the identity in \eqref{prop:trace:L1:eq}, and the inequality follows from \eqref{eq:Lip}. For the $L^1(\FB(u))$ version of  this inequality, apply \eqref{prop:trace:L1:eq} to $\sqrt{\psi^2+\d^2}-\d\in C^1_c(\ol{\O}\cap D)$, whose gradient is bounded by $|\n\psi|$, and let $\d\downarrow 0$. Finally, in order to obtain \eqref{prop:trace:L2:eq}, apply \eqref{prop:trace:L1:eq} to $\psi=\f^2$ for $\f\in C^1_c(\ol{\O}\cap D)$ and then use a density argument.
\end{proof}
 
On the basis of \eqref{prop:trace:L1:eq} and the scale-invariant $W^{1,1}$-Sobolev inequality, we derive the following particular bulk Sobolev inequality.  

\begin{prop}[Sobolev inequality]\label{prop:Sobolev}
For every $1 \leq  p<n$ and every $w\in C^1_c(\ol{\O}\cap D)$,
\[
\|w\|_{L^{p^*}(\O)} \leq  C_S\|\n w\|_{L^p(\O)},\qquad p^*=\frac{np}{n-p},\qquad C_S=C_S(n,p,L):=c_n(1+L)\frac{p(n-1)}{n-p},
\]
where $c_n$ is the constant in the (scale-invariant) Sobolev inequality $\|f\|_{L^{\frac{n}{n-1}}(\R^n)} \leq  c_n\|\n f\|_{L^1(\R^n)}$, $f\in W^{1,1}(\R^n)$.
\end{prop}
\begin{proof}
Let $\psi\in C^1_c(\ol{\O}\cap D)$ and write $d(x):=\text{dist}(x,\FB(u))$. For $\e>0$ let
\[
\chi_\e(x):=\min\{1,d(x)/\e\}\ \text{ in }\O,\qquad \chi_\e(x):=0\ \text{ in }\R^n\setminus\O ,
\]
so that $\chi_\e=1$ on $\{x\in\O:\ d(x)>\e\}$, $|\n\chi_\e| \leq 1/\e$, and $\n\chi_\e$ is supported in $\O_\e:=\{x\in\O:\ d(x)<\e\}$. The function $\psi\chi_\e$ (extended by zero outside $\O$) is Lipschitz, vanishes on $\FB(u)$ and has compact support in $D$, so it belongs to $W^{1,1}(\R^n)$ and the Sobolev inequality in $\R^n$ gives
\begin{equation}\label{eq:Sobcutoff}
\|\psi\chi_\e\|_{L^{\frac{n}{n-1}}(\O)} \leq  c_n\int_\O|\n(\psi\chi_\e)|\,dx \leq  c_n\int_\O|\n\psi|\,dx+\frac{c_n}{\e}\int_{\O_\e}|\psi|\,dx .
\end{equation}
Since $\FB(u)\cap\supp\psi$ is a compact piece of a smooth hypersurface, for $\e$ small every $x\in\O_\e\cap\supp\psi$ can be written uniquely as $x=y-t\nu(y)$ with $y\in\FB(u)$ and $t=d(x)\in(0,\e)$, and the Jacobian of $(y,t)\mapsto y - t\nu(y)$ equals $1+O(t)$ uniformly. By the uniform continuity of $\psi$,
\[
\limsup_{\e\downarrow 0}\frac{1}{\e}\int_{\O_\e} |\psi|\,dx=\lim_{\e\downarrow 0} \frac{1}{\e}\int_0^\e\int_{\FB(u)} |\psi(y-t\nu(y))| (1+O(t)) \, d\s_y\,dt=\int_{\FB(u)} |\psi|\,d\s \leq  L\int_\O|\n\psi|\,dx,
\]
where the last inequality is Proposition \ref{prop:trace:L1}. Since $\chi_\e\uparrow 1$ in $\O$, letting $\e\downarrow 0$ in \eqref{eq:Sobcutoff} and using monotone convergence on the left, we obtain
\begin{equation}\label{eq:SobolevL1}
\|\psi\|_{L^{\frac{n}{n-1}}(\O)} \leq  c_n(1+L)\|\n\psi\|_{L^1(\O)} ,
\end{equation}
which is the case $p=1$.
For $1<p<n$ apply \eqref{eq:SobolevL1} to $\psi=|w|^a\in C^1_c(\ol{\O}\cap D)$ with $a:=\frac{p(n-1)}{n-p}>1$, and use H\"older's inequality:
\[
\|w\|_{L^{p^*}(\O)}^a=\||w|^a\|_{L^{\frac{n}{n-1}}(\O)} \leq  c_n a (1+L) \int_\O|w|^{a-1}|\n w|\,dx \leq  c_n a (1+L) \|\n w\|_{L^p(\O)}\|w\|_{L^{p^*}(\O)}^{a-1},
\]
since $\frac{a n}{n-1}=(a-1)\frac{p}{p-1}=p^*$. As $\|w\|_{L^{p^*}(\O)}<\infty$, the claim follows.
\end{proof}
 
We will also need the following Sobolev trace inequality on the one-phase domains $\O$:
\begin{prop}\label{prop:trace:interpol}
For every $1 \leq  p <n$ and $\theta\in [0,1]$,
\[
\|w\|_{L^{\frac{n-1}{n}p^*}(\FB(u))}  \leq  C \|\nabla w\|^{ \frac{n}{n-1}\left(\frac{1}{p^*} + \theta\frac{p-1}{p}\right)}_{L^p(\O)}\|w\|^{(1-\theta)\frac{n}{n-1}\frac{p-1}{p}}_{L^{p^*}(\O)} \quad \text{for all} \quad w \in C^{1}_c(\ol{\O}\cap D),
\]
where $p^*=\frac{np}{n-p}$ is the Sobolev conjugate exponent and $C>0$ is a constant that depends only on $n$, $p$ and the Lipschitz constant $L$ of $u$.
 
In particular, if $u:\R^n \to [0,\infty)$ is a global classical solution of \eqref{FBP} and $\de \O\neq \emptyset$, the inequality reads for $p=2<n$ and $\theta = 1$:
\begin{equation}\label{prop:trace:interpol:L2}
\|w\|_{L^{\frac{2(n-1)}{n-2}}(\de\O)}  \leq  C_* \|\nabla w\|_{L^2(\O)} \quad \text{for all } w \in C^1_c(\ol{\O}),
\end{equation}
for a dimensional constant $C_*=C_*(n)>0$. 
\end{prop}
\begin{proof}
Let $q:=\frac{n-1}{n}p^*=\frac{(n-1)p}{n-p}$. If $p=1$, then $q=1$ and the claim is the last statement of Proposition \ref{prop:trace:L1}. If $p>1$, then $q>1$ and $\psi=|w|^q\in C^1_c(\ol{\O}\cap D)$; applying \eqref{prop:trace:L1:eq} to $\psi$ one obtains
\begin{equation*}
\|w\|^q_{L^q(\FB(u))} \leq L q \int_{\O} |\nabla w| |w|^{q-1} \, dx \leq Lq \|\nabla w\|_{L^p(\O)}\|w\|^{q-1}_{L^{\frac{(q-1)p}{p-1}}(\O)},
\end{equation*}
after an application of the H\"older inequality. For $q=\frac{n-1}{n}p^*$, we have $\frac{(q-1)p}{p-1} = p^*$, $\frac1q=\frac{n}{n-1}\frac{1}{p^*}$ and $\frac{q-1}{q}=\frac{n}{n-1}\frac{p-1}{p}$, so that
\begin{equation*}
\|w\|_{L^{\frac{n-1}{n}p^*}(\FB(u))} \leq (Lq)^{1/q} \|\nabla w\|^{\frac{n}{n-1}\frac{1}{p^*}}_{L^p(\O)}\|w\|^{\frac{n}{n-1}\frac{p-1}{p}}_{L^{p^*}(\O)}.
\end{equation*}
Writing $\|w\|_{L^{p^*}(\O)}=\|w\|^{\theta}_{L^{p^*}(\O)}\|w\|^{1-\theta}_{L^{p^*}(\O)}$ and using the Sobolev inequality from the previous Proposition \ref{prop:Sobolev} on the first factor, we obtain the desired interpolation inequality
\begin{equation*}
\|w\|_{L^{\frac{n-1}{n}p^*}(\FB(u))} \leq (Lq)^{1/q}C_S^{\th\frac{q-1}{q}} \|\nabla w\|^{ \frac{n}{n-1}\left(\frac{1}{p^*} + \theta\frac{p-1}{p}\right)}_{L^p(\O)}\|w\|^{(1-\theta)\frac{n}{n-1}\frac{p-1}{p}}_{L^{p^*}(\O)}.
\end{equation*}
Taking $p=2$ and $\th=1$ we have $q=s=\frac{2(n-1)}{n-2}$ and recover \eqref{prop:trace:interpol:L2} with $C_*=(Ls)^{1/s}C_S^{(s-1)/s}$. For global solutions $L=1$, so $C_*$ depends only on $n$.
\end{proof}

\section*{Acknowledgements and declarations}
 
\subsection*{Acknowledgements}
The authors were partially supported by Proyecto ANID Fondecyt Regular No.\ 1241588.
 
\subsection*{Declaration of competing interest}
The authors report that there are no competing interests to declare.
 
\subsection*{Declaration of generative AI and AI-assisted technologies in the manuscript preparation process} AI (Claude Opus 5.5) was used to generate the construction of the semigroup operator for the weighted Dirichlet-to-Neumann operator and its kernel in Section \ref{sec:Steklov}, which we have independently verified. We also used the AI to review the manuscript, in the process of which we learned about the Cwikel--Lieb--Rozenblum inequality and the alternative route to Theorem \ref{thm:main} (Remark \ref{rem:FLS}). The presented theorems, their proofs and the exposition in this paper are the work of the authors.

\bibliography{ftmc_bib_unif}

\end{document}